\documentclass[12pt]{article}

\usepackage{amsmath, amssymb, amsthm, amsfonts, amsbsy, amscd}
\usepackage{mathtools}
\usepackage{mathrsfs, dsfont, bbm, cases, extarrows, pifont, latexsym}

\usepackage{indentfirst}
\usepackage{setspace}
\usepackage{enumerate}
\usepackage{diagbox, arydshln, tabularx, multirow}
\usepackage{graphicx, epsfig}
\usepackage[normalem]{ulem}
\usepackage{caption, subcaption}
\usepackage[sectionbib]{chapterbib}

\input xy
\usepackage{tikz}
\usepackage{tikz-cd}
\usetikzlibrary{
	decorations.pathreplacing, decorations.markings, cd,
	shapes.geometric, arrows, arrows.meta, graphs, positioning,
	matrix, decorations.pathmorphing, math, calc, intersections,
	through, angles, shadows, quotes, spy, datavisualization,
	datavisualization.formats.functions, plotmarks
}
\tikzset{every picture/.style={samples=300,smooth,line join=round,thick,>=stealth}}

\usepackage[final,allcolors=blue,colorlinks=true]{hyperref}

\usepackage{fancyhdr}
\tikzset{
	on each segment/.style={
		decorate,
		decoration={
			show path construction,
			moveto code={},
			lineto code={
				\path [#1] (\tikzinputsegmentfirst) -- (\tikzinputsegmentlast);
			},
			curveto code={
				\path [#1] (\tikzinputsegmentfirst)
				.. controls (\tikzinputsegmentsupporta) and (\tikzinputsegmentsupportb) ..
				(\tikzinputsegmentlast);
			},
			closepath code={
				\path [#1] (\tikzinputsegmentfirst) -- (\tikzinputsegmentlast);
			},
		},
	},
	mid arrow/.style={postaction={decorate,decoration={
				markings,
				mark=at position .5 with {\arrow[#1]{stealth}}
	}}},
}

\numberwithin{equation}{section}

\theoremstyle{plain}
\newtheorem{theorem}{Theorem}[section]

\newtheorem{lemma}[theorem]{Lemma}
\newtheorem{proposition}[theorem]{Proposition}

\theoremstyle{definition}
\newtheorem{definition}[theorem]{Definition}

\newtheorem{remark}[theorem]{Remark}

\def\XXint#1#2#3{{\setbox0=\hbox{$#1{#2#3}{\int}$}
		\vcenter{\hbox{$#2#3$}}\kern-.5\wd0}}

\DeclareMathSymbol{\subseteq}{\mathrel}{symbols}{"12}
\DeclareMathSymbol{\supseteq}{\mathrel}{symbols}{"13} 
\DeclareMathSymbol{\subsetneq}{\mathrel}{AMSb}{"28}                  \DeclareMathSymbol{\supsetneq}{\mathrel}{AMSb}{"29}                
\DeclareMathSymbol{\nsubseteq}{\mathrel}{AMSb}{"2A}                  

\DeclareMathSymbol{\nsupseteq}{\mathrel}{AMSb}{"2B}
\DeclareMathDelimiter{\langle}{\mathop}{symbols}{"68}{largesymbols}{"0A}
\DeclareMathDelimiter{\rangle}{\mathclose}{symbols}{"69}{largesymbols}{"0B}
\DeclareSymbolFont{txfontsA}{U}{txmia}{m}{it}
\SetSymbolFont{txfontsA}{bold}{U}{txmia}{bx}{it}
\DeclareFontSubstitution{U}{txmia}{m}{it}
\DeclareMathSymbol{\upalpha}{\mathord}{txfontsA}{"0B}
\DeclareMathSymbol{\upbeta}{\mathord}{txfontsA}{"0C}
\DeclareMathSymbol{\upgamma}{\mathord}{txfontsA}{"0D}
\DeclareMathSymbol{\updelta}{\mathord}{txfontsA}{"0E}
\DeclareMathSymbol{\upepsilon}{\mathord}{txfontsA}{"0F}
\DeclareMathSymbol{\upzeta}{\mathord}{txfontsA}{"10}
\DeclareMathSymbol{\upeta}{\mathord}{txfontsA}{"11}
\DeclareMathSymbol{\uptheta}{\mathord}{txfontsA}{"12}
\DeclareMathSymbol{\upiota}{\mathord}{txfontsA}{"13}
\DeclareMathSymbol{\upkappa}{\mathord}{txfontsA}{"14}
\DeclareMathSymbol{\uplambda}{\mathord}{txfontsA}{"15}
\DeclareMathSymbol{\upmu}{\mathord}{txfontsA}{"16}
\DeclareMathSymbol{\upnu}{\mathord}{txfontsA}{"17}
\DeclareMathSymbol{\upxi}{\mathord}{txfontsA}{"18}
\DeclareMathSymbol{\uppi}{\mathord}{txfontsA}{"19}
\DeclareMathSymbol{\uprho}{\mathord}{txfontsA}{"1A}
\DeclareMathSymbol{\upsigma}{\mathord}{txfontsA}{"1B}
\DeclareMathSymbol{\uptau}{\mathord}{txfontsA}{"1C}
\DeclareMathSymbol{\upupsilon}{\mathord}{txfontsA}{"1D}
\DeclareMathSymbol{\upphi}{\mathord}{txfontsA}{"1E}
\DeclareMathSymbol{\upchi}{\mathord}{txfontsA}{"1F}
\DeclareMathSymbol{\uppsi}{\mathord}{txfontsA}{"20}
\DeclareMathSymbol{\upomega}{\mathord}{txfontsA}{"21}
\DeclareMathSymbol{\upvarepsilon}{\mathord}{txfontsA}{"22}
\DeclareMathSymbol{\upvartheta}{\mathord}{txfontsA}{"23}
\DeclareMathSymbol{\upvarpi}{\mathord}{txfontsA}{"24}
\DeclareMathSymbol{\upvarrho}{\mathord}{txfontsA}{"25}
\DeclareMathSymbol{\upvarsigma}{\mathord}{txfontsA}{"26}
\DeclareMathSymbol{\upvarphi}{\mathord}{txfontsA}{"27}                 
\DeclareSymbolFont{ugmL}{OMX}{mdugm}{m}{n}
\SetSymbolFont{ugmL}{bold}{OMX}{mdugm}{b}{n}
\DeclareMathAccent{\wideparen}{\mathord}{ugmL}{"F3}

\def\pt{\partial}

\def\ra{\rightarrow}

\def\s{\subseteq}

\def\e{\epsilon}

\def\ol{\overline}

\def\vp{\varphi}
\def\lg{\langle}

\def\rg{\rangle}

\def\es{\emptyset}

\def\pt{\partial}

\def\Om{\Omega}
\def\la{\lambda}
\def\al{\alpha}
\def\be{\beta}
\def\de{\delta}

\def\Ga{\Gamma}

\def\ts{\times}

\def\iy{\infty}

\def\f{\frac}

\def\df{\mathrm d}

\def\wt{\widetilde}
\def\wh{\widehat}

\def\hra{\hookrightarrow}

\def\mcA{\mathcal{A}}

\def\mcV{\mathcal{V}}

\def\mcD{\mathcal{D}}

	\DeclareMathOperator{\Div}{div}

	\DeclareMathOperator{\supp}{{supp}}

	\newcommand{\R}{\mathbb R}
	\newcommand{\N}{\mathbb N}

\begin{document}
\title{On Well-Posedness of a Degenerate Parabolic Equation Subject to Neumann Boundary Conditions and Its Application in Shape Design}

\author{ 	Dong-Hui Yang 
	\thanks{ School of Mathematics and Statistics, Central South University, Changsha 410075, P.R. China, donghyang@outlook.com}~~~
	Mengze Gu
	\thanks{The corresponding author: School of Mathematics and Science, Changsha Normal University, Changsha 410083, China, gu3059268737@gmail.com}~~~
	Ghadir Shokor
	\thanks{School of Mathematics and Statistics, Beijing Institute of Technology, Beijing 100081, P.R. China, ghadirshokor1@gmail.com}~~~
	Wei Zhao	
	\thanks{School of Software Engineering, Changsha Institute of Technology, Changsha 410200, China, zhaowei1@ccsut.edu.cn}}

\date{}

\maketitle{}

\begin{abstract}
We study the parabolic equation $\partial_t y-\operatorname{div}(x_N^\alpha\nabla y)=f$ on $\Omega=(0,1)^N$, where $N\ge2$ and $1\le\alpha<2$, with homogeneous conormal data on the degenerate face and homogeneous Dirichlet data on the remaining boundary. We establish well-posedness in weighted Sobolev spaces and show that the vanishing conormal condition is encoded in the operator domain. By retracting the degenerate face, we construct uniformly parabolic approximating problems and derive estimates independent of the retraction parameter. For initial data in the weighted energy space, we prove that the zero extensions of the approximating solutions converge strongly in $L^2(\Omega\times(0,T))$ to the solution of the degenerate problem.


\medskip

\end{abstract}

\section{Introduction}\label{S1}
Shape design has its origins in classical variational problems concerning the dependence of physical and spectral quantities on geometry. In its modern formulation, the domain or a distinguished region becomes a design variable for a system governed by partial differential equations. A central question is whether an optimal geometry exists and whether the corresponding states remain stable under domain variation. The early work of Chenais \cite{Chenais} provided an important contribution to the existence theory for domain identification. Subsequent developments included optimization over convex domains \cite{Buttazzo} and starlike domains \cite{He}. Guo and Yang studied compact classes of open sets under the Hausdorff distance \cite{Guo2} and convergence of boundary Hausdorff measures \cite{Guo1}, providing existence results for associated shape optimization problems. Spectral optimization forms another major part of this theory \cite{Henrot}.

The scope of shape design has expanded to problems in fluid mechanics, evolution equations, and observation of distributed systems. Representative results include shape optimization for elliptic equations in exterior domains \cite{Wang} and stationary Navier--Stokes equations \cite{Wang1}. Murea and Tiba \cite{Tiba} developed a penalization approach that allows simultaneous changes in the boundary and topology. In control theory, Privat, Tr\'elat and Zuazua \cite{Privat} studied the optimal location of observation regions for wave and Schr\"odinger equations, including systems with Neumann boundary conditions. The variational, Sobolev, and evolution theories presented in \cite{Brezis,Evans,Lions1,Pazy} provide standard analytical tools for studying the associated state equations.

Boundary degeneracy introduces additional difficulties into this analysis. When the diffusion coefficient vanishes at the boundary, the energy controls a weighted gradient, and the usual trace and regularity properties need to be reconsidered. Weighted inequalities and potential theory provide important background for this purpose \cite{GC,Heinonen}. The approximation of degenerate quadratic functionals was investigated by Greco \cite{Greco}, illustrating the role of variational convergence in singular limits. For degenerate parabolic equations, the monograph of Cannarsa, Martinez and Vancostenoble \cite{Cannarsa} developed global Carleman estimates and their applications. Carleman estimates and controllability results for equations with boundary degeneracy in two dimensions were obtained in \cite{Araruna}. Such results also reveal the need for approximation procedures that preserve the relevant energy bounds while allowing calculations on domains where the diffusion is strictly positive.

A recent development uses shape design as a method for approximating degenerate equations. The domain is modified near the degenerate set to produce nondegenerate problems whose solutions can be compared with the original state. Guo, Yang and Zhong \cite{Guo} developed this approach for degenerate elliptic and parabolic equations and applied it to Carleman estimates and null controllability. Related work treated parabolic equations with boundary degeneracy in higher dimensions and applications to boundary observability \cite{Yang8}. The method was also investigated for hyperbolic equations with a degenerate boundary point \cite{Yang3} and with boundary degeneracy \cite{Yang6}. More recently, Yang, Gu, Shokor and Zhou \cite{Yang11} introduced a shape design method for two-dimensional degenerate parabolic equations with mixed Dirichlet and Neumann boundary conditions. These studies establish a growing connection between domain approximation and the analysis of degenerate evolution equations.



To the best of our knowledge, relatively few studies have addressed shape design approximation for degenerate parabolic equations with Neumann conditions on the degenerate boundary. Here we investigate the strongly degenerate case in which the diffusion degenerates in every spatial direction. Specifically, we consider the following initial-boundary value problem:
\begin{equation}\label{01.08.1}
	\begin{cases}
		\partial_{t}y - \operatorname{div}(x_N^{\alpha}\nabla y) = f, & \text{in } Q, \\
		x_N^{\alpha}\frac{\partial y}{\partial \nu} = 0, & \text{on } \Gamma_N^0 \times (0,T), \\
		y = 0, & \text{on } (\partial\Omega - \Gamma_N^0) \times (0,T), \\
		y(0) = y^0, & \text{in } \Omega,
	\end{cases}
\end{equation}
where $N\ge2$ is an integer, $\alpha\in[1,2)$ is a given constant, $\Omega=(0,1)^N$, and $Q=\Omega\times(0,T)$ with $T>0$. The boundary faces are defined by
\[
\Gamma_i^j
=\{x\in\overline{\Omega}:x_i=j\},
\qquad
i\in J_N:=\{1,\ldots,N\},\quad j\in\{0,1\}.
\]
We also set
\[
\Gamma=\partial\Omega\setminus\Gamma_N^0,
\qquad C_{N-1}=(0,1)^{N-1}.
\]
Additionally, we assume that $f \in L^2(Q)$ and $y^0 \in L^2(\Omega)$. We define the weight function and the degenerate elliptic operator by
\begin{equation*}
	w(x) = x_N^{\alpha}, \quad \mathcal{A}y = -\operatorname{div}(x_N^{\alpha} \nabla y).
\end{equation*}

Our main results concern the interpretation of the Neumann condition, well-posedness, and domain approximation for \eqref{01.08.1}. The density property established in Lemma~\ref{12.01.L2} yields Green's formula and shows that the homogeneous conormal condition on the degenerate face is encoded in the operator domain, as stated in Theorem~\ref{12.02.T1}. Theorem~\ref{12.09.T1} establishes existence and uniqueness of weak solutions for initial data in $L^2(\Omega)$ and forcing terms in $L^2(Q)$. We then approximate the degenerate problem by uniformly parabolic problems on $\Omega_\delta=(0,1)^{N-1}\times(\delta,1)$, retaining a homogeneous Neumann condition on the retracted face. Estimates independent of $\delta$ provide the basis for the convergence analysis. For initial data in the weighted energy space $V$ introduced in Section~\ref{S2.3}, Theorem~\ref{11.04.T1} proves that the zero extensions of the approximating solutions converge strongly in $L^2(Q)$ to the solution of \eqref{01.08.1}.

Section~\ref{S2} develops the weighted Sobolev space framework, including density and trace properties, Hardy inequalities, and Green's formula. Section~\ref{S3} introduces the approximating problems, studies the associated operators and weak solutions, and establishes convergence as the retracted face approaches the degenerate boundary. The proofs of the well-posedness theorem, the equivalent weak formulation, and the regularity estimates are collected in Section~\ref{SA}.

\section{Preliminaries}\label{S2} 
\subsection{Weighted Sobolev spaces}\label{S2.1}
Define the weighted Sobolev space 
\begin{equation*}
	\wh H^1(\Om; w) = \left\{ u \in L^2(\Om) \colon \nabla u \in [\mcD'(\Om)]^N \text{ and } \int_\Om |\nabla u|^2 w \, dx < +\infty \right\},
\end{equation*}
with inner product and norm defined by 
\begin{equation}\label{12.01.3}
	(u, v)_{\wh H^1(\Om; w)} = \int_\Om (\nabla u \cdot \nabla v) w \, dx + \int_\Om u v \, dx, \quad \|u\|_{\wh H^1(\Om; w)} = (u, u)_{\wh H^1(\Om; w)}^{\f{1}{2}}. 
\end{equation}
Set
\begin{equation}\label{12.01.2}
	H^1(\Om; w) = \text{the closure of } C^\infty(\overline{\Om}) \text{ in } \wh H^1(\Om; w). 
\end{equation}

Define
\begin{equation*}
	H^2(\Om; w) = \left\{ u \in H^1(\Om; w) \colon \mathcal{A} u \in L^2(\Om) \right\},
\end{equation*}
with inner product and norm defined by 
\begin{equation*}
	(u, v)_{H^2(\Om; w)} = \int_\Om (\mathcal{A} u)(\mathcal{A} v) \, dx + (u, v)_{H^1(\Om; w)}, \quad \|u\|_{H^2(\Om; w)} = (u, u)_{H^2(\Om; w)}^{\f{1}{2}}. 
\end{equation*}
From \cite{GC,Heinonen}, it follows that $H^2(\Om; w)$, $H^1(\Om; w)$, and $\wh H^1(\Om; w)$ are Hilbert spaces.

\begin{lemma}\label{12.01.L1}
	We have $\wh H^1(\Om;w) = H^1(\Om;w)$.
\end{lemma}

\begin{proof}
	Since $H^1(\Om;w)\s \wh H^1(\Om;w)$, we only need to show that $C^\iy(\ol\Om)$ is dense in $\wh H^1(\Om;w)$. 
	
	Let $\wh u\in \wh H^1(\Om;w)$ and fix $\e > 0$. Set $x'=(x_1,\ldots, x_{N-1})$ and $C_{N-1}=(0,1)^{N-1}$. For each $\de\in (0,\f{1}{4})$, define
	\begin{equation*}
		u_\de(x',x_N)=
		\begin{cases}
			\wh u(x',x_N), &x'\in C_{N-1},\, x_N\in [\de,1),\\
			\wh u(x',2\de-x_N), & x'\in C_{N-1},\, x_N\in (0,\de). 
		\end{cases}
	\end{equation*}
	Note that $\wh u \in H^1(C_{N-1}\times (\de,1))$ because $w(x) = x_N^\al \ge \de^\al > 0$ on $C_{N-1}\times (\de,1)$. By reflection across $x_N = \de$, we have $u_\de \in H^1(\Om)$, and  
	\begin{equation*}
		\begin{split}
			\int_\Om |\nabla u_\de|^2\df x
			&= \int_{C_{N-1}} \int_\de^1 |\nabla \wh u(x',x_N)|^2 \df x_N \df x' + \int_{C_{N-1}} \int_0^\de |\nabla \wh u(x',2\de-x_N)|^2 \df x_N \df x' \\
			&= \int_{C_{N-1}} \int_\de^1 |\nabla \wh u(x',x_N)|^2 \df x_N \df x' + \int_{C_{N-1}} \int_\de^{2\de} |\nabla \wh u(x',s)|^2 \df s \df x' \\
			&\le 2 \int_{C_{N-1}} \int_\de^1 |\nabla \wh u(x',x_N)|^2 \df x_N \df x' \le \f{2}{\de^\al} \int_{C_{N-1}} \int_\de^1 |\nabla \wh u(x',x_N)|^2 x_N^\al \df x_N \df x' < +\iy.
		\end{split}
	\end{equation*}
	
	Next, observing that $u_\de - \wh u = 0$ on $C_{N-1}\times [\de,1)$, we have
	\begin{equation*}
		\begin{split}
			\int_\Om |u_\de - \wh u|^2 \df x 
			&= \int_{C_{N-1}} \int_0^\de |\wh u(x',2\de-x_N) - \wh u(x',x_N)|^2 \df x_N \df x' \\
			&\le 2 \int_{C_{N-1}} \int_\de^{2\de} |\wh u(x',s)|^2 \df s \df x'+ 2 \int_{C_{N-1}} \int_0^\de |\wh u(x',x_N)|^2 \df x_N \df x' \to 0  \text{ as }\de\ra 0^+.
		\end{split}
	\end{equation*}
	Similarly, since $0 < x_N < 2\de - x_N$ for $x_N \in (0,\de)$ and $\al > 0$, we obtain
	\begin{equation*}
		\begin{split}
			&\int_\Om |\nabla u_\de - \nabla \wh u|^2 x_N^\al \df x \\
			&= \int_{C_{N-1}} \int_0^\de |\nabla u_\de(x',x_N) - \nabla \wh u(x',x_N)|^2 x_N^\al \df x_N \df x' \\
			&\le 2 \int_{C_{N-1}} \int_0^\de |\nabla \wh u(x',2\de-x_N)|^2 (2\de-x_N)^\al \df x_N \df x' + 2 \int_{C_{N-1}} \int_0^\de |\nabla \wh u(x',x_N)|^2 x_N^\al \df x_N \df x' \\
			&= 2 \int_{C_{N-1}} \int_\de^{2\de} |\nabla \wh u(x',s)|^2 s^\al \df s \df x' + 2 \int_{C_{N-1}} \int_0^\de |\nabla \wh u(x',x_N)|^2 x_N^\al \df x_N \df x' \to 0
		\end{split}
	\end{equation*}
	as $\de \to 0^+$. Thus, there exists $\de_0 \in (0,\f{1}{4})$ such that
	\begin{equation*}
		\|u_{\de_0} - \wh u\|_{\wh H^1(\Om;w)} < \f{\e}{2}.
	\end{equation*}
	
	Finally, since $u_{\de_0} \in H^1(\Om)$ and $C^\iy(\ol\Om)$ is dense in $H^1(\Om)$, there exists $\varphi \in C^\iy(\ol\Om)$ such that $\|\varphi - u_{\de_0}\|_{H^1(\Om)} < \f{\e}{2}$. Since $w(x) = x_N^\al \le 1$ on $\Om$, we have $\|\varphi - u_{\de_0}\|_{\wh H^1(\Om;w)} \le \|\varphi - u_{\de_0}\|_{H^1(\Om)} < \f{\e}{2}$. Hence
	\begin{equation*}
		\|\varphi - \wh u\|_{\wh H^1(\Om;w)} \le \|\varphi - u_{\de_0}\|_{\wh H^1(\Om;w)} + \|u_{\de_0} - \wh u\|_{\wh H^1(\Om;w)} < \e,
	\end{equation*}
	which proves that $C^\iy(\ol\Om)$ is dense in $\wh H^1(\Om;w)$. This completes the proof. 
\end{proof}

\subsection{Trace}\label{S2.2}

\begin{lemma}\label{10.05.L1}
	Let $\de \in (0, \f{1}{4})$. Then the trace operator
	\begin{equation*}
		T^\de \colon H^1(\Om; w) \to L^2(\pt\Om \cap \{x_N > \de\})
	\end{equation*}
	is well-defined as a bounded linear operator, satisfying
	\begin{equation*}
		T^\de u = u  \quad \text{on } \pt\Om \cap \{x_N > \de\}
	\end{equation*}
	for every $u \in C^\iy(\ol\Om)$.
\end{lemma}

\begin{proof}
	Note that $\pt\Om \cap \{x_N > \de\}$ consists of $\Ga_i^j \cap \{x_N > \de\}$ for $i \in J_{N-1}$, $j \in \{0,1\}$, together with $\Ga_N^1$ (up to a set of $(N-1)$-dimensional surface measure zero). We only prove the trace estimate on $\Ga_1^0 \cap \{x_N > \de\}$, as the estimates on the remaining faces follow by similar arguments.
	
	Choose a cut-off function $\xi = \xi(x_N) \in C^\iy(\mathbb{R})$ with $0 \leq \xi \leq 1$ such that
	\begin{equation*}
		\xi(x_N) = 0  \text{ for } x_N \le \f{1}{2}\de, \quad \xi(x_N) = 1  \text{ for } x_N \ge \de.
	\end{equation*}
	Choose another cut-off function $\zeta = \zeta(x_1) \in C^\iy(\mathbb{R})$ with $0 \leq \zeta \leq 1$ such that
	\begin{equation*}
		\zeta(x_1) = 1  \text{ for } x_1 \leq \f{1}{4}, \quad \zeta(x_1) = 0  \text{ for } x_1 \geq \f{1}{2},  \text{ and }  |\zeta'| \leq C,
	\end{equation*}
	where $C > 0$ is an absolute constant. Then, for each $u \in C^\iy(\ol\Om)$, using the fundamental theorem of calculus along $x_1$ and Young's inequality, we obtain
	\begin{equation*}
		\begin{split}
			\int_{\Ga_1^0} u^2 \xi \, \df S &= \int_{\Ga_1^0} u^2 \zeta \xi \, \df S = -\int_{\Om} \pt_{x_1}(u^2 \zeta \xi) \, \df x= -\int_{\Om} \zeta' u^2 \xi \, \df x - 2\int_{\Om} \zeta u (\pt_{x_1} u) \xi \, \df x \\
			&\leq C \int_{(\f{1}{4}, \f{1}{2}) \times C_{N-1}} u^2 \xi \, \df x + \int_{\Om} \zeta u^2 \xi x_N^{-\al} \, \df x + \int_{\Om} \zeta x_N^\al (\pt_{x_1} u)^2 \xi \, \df x \\
			&\leq C \int_{(\f{1}{4}, \f{1}{2}) \times C_{N-1}} u^2 \, \df x + \left(\f{\de}{2}\right)^{-\al} \int_{\Om} u^2 \, \df x + \int_{\Om} x_N^\al (\pt_{x_1} u)^2 \, \df x.
		\end{split}
	\end{equation*}
	Since $\xi = 1$ on $\Ga_1^0 \cap \{x_N > \de\}$ and $\xi \ge 0$, it follows that
	\begin{equation}\label{12.01.4}
		\int_{\Ga_1^0 \cap \{x_N > \de\}} u^2 \, \df S \leq C(1 + \de^{-\al}) \|u\|_{H^1(\Om;w)}^2,
	\end{equation}
	where $C > 0$ depends only on $\al$. Combining \eqref{12.01.4} with the analogous estimates on the remaining faces of $\pt\Om \cap \{x_N > \de\}$, we conclude that $\|u\|_{L^2(\pt\Om \cap \{x_N > \de\})} \le C_\de \|u\|_{H^1(\Om;w)}$ for all $u \in C^\iy(\ol\Om)$, where $C_\de > 0$ depends only on $\al$, $N$, and $\de$. By the density of $C^\iy(\ol\Om)$ in $H^1(\Om;w)$ (see \eqref{12.01.2}), the trace operator extends uniquely to a bounded linear operator $T^\de \colon H^1(\Om;w) \to L^2(\pt\Om \cap \{x_N > \de\})$. This completes the proof. 
\end{proof}

\begin{lemma}\label{12.02.L1}
	Let $\al=1$. There exists a constant $C > 0$ such that for every $u \in H^1(\Om;w)$,
	\begin{equation*}
		\|Tu\|_{L^2(\Ga)} \le C\|u\|_{H^1(\Om;w)},
	\end{equation*}
	where $T \colon H^1(\Om;w) \to L^2(\Ga)$ is the unique continuous extension of the boundary trace operator $u \mapsto u|_{\Ga}$ on $C^\iy(\ol\Om)$.
\end{lemma}

\begin{proof}
	By Lemma~\ref{12.01.L1} and a standard density argument, it suffices to establish the desired estimate for $u \in C^\iy(\ol\Om)$. Recall that $\Ga$ is the union of $\Ga_i^j$ for $i \in \{1, \ldots, N-1\}$, $j \in \{0,1\}$, together with $\Ga_N^1$ (up to a set of $(N-1)$-dimensional surface measure zero).
	
	{\it Step 1}. Estimate on $\Ga_1^0$ and $\Ga_N^1$.
	
	Choose a cut-off function $\zeta = \zeta(x_N) \in C^\iy(\R)$ satisfying $0 \le \zeta \le 1$, $\zeta = 1$ on $(-\iy, \f{1}{2})$, and $\zeta = 0$ on $(\f{3}{4}, +\iy)$. Set $v = \zeta u$, denote the wedge-shaped Lipschitz domain
	\begin{equation*}
		\triangle = \{x \in \Om \colon 0 < x_1 < x_N < 1\},
	\end{equation*}
	and define the vector field $F(x) = (x_N^{-1}x_1, 0, \ldots, 0, 1)$ for $x \in \triangle$, together with
	\begin{equation*}
		I = \int_\triangle x_N^{-1} v^2 \, \df x, \quad E = \int_\triangle x_N |\nabla v|^2 \, \df x.
	\end{equation*}
	Clearly, $\Div F = x_N^{-1}$ and $|F|^2 = x_N^{-2}x_1^2 + 1 \le 2$ on $\triangle$. Notice that on the boundary faces of $\triangle$: $F \cdot \nu = 0$ on $\{x_1 = 0\} \cap \pt\triangle$ (where $\nu = (-1, 0, \ldots, 0)$), $F \cdot \nu = 0$ on $\{x_1 = x_N\} \cap \pt\triangle$ (where $\nu = \f{1}{\sqrt{2}}(1, 0, \ldots, 0, -1)$), $F \cdot \nu = 0$ on $\{x_i = 0\} \cap \pt\triangle$ and $\{x_i = 1\} \cap \pt\triangle$ for each $i \in \{2, \ldots, N-1\}$ (where $\nu = \mp e_i$), and $v = 0$ on $\{x_N = 1\} \cap \pt\triangle$. Note also that near the singular edge $\{x_N = 0\} \cap \pt\triangle$, we have $|v^2 F| \le \sqrt{2}\|u\|_{L^\iy(\Om)}^2$, so the surface flux on $\{x_N = \eta\} \cap \triangle$ vanishes as $\eta \to 0^+$. Applying the divergence theorem to $v^2 F$ on $\triangle \cap \{x_N > \eta\}$ and letting $\eta \to 0^+$, we obtain
	\begin{equation*}
		I = \int_\triangle v^2 \Div F \, \df x = -2\int_\triangle v F \cdot \nabla v \, \df x \le 2\int_\triangle \left(x_N^{-\f{1}{2}}|v|\right)\left(|F| x_N^\f{1}{2}|\nabla v|\right) \df x \le 2\sqrt{2}\, I^\f{1}{2} E^{\f{1}{2}},
	\end{equation*}
	which implies $I \le 8E$.
	
	Next, write $x = (x_1, x'', x_N)$ with $x'' = (x_2, \ldots, x_{N-1}) \in (0,1)^{N-2}$ (omitting $x''$ when $N=2$). For any $0 < s < x_N < 1$, writing $v(0, x'', x_N) = v(s, x'', x_N) - \int_0^s \pt_{x_1}v(\tau, x'', x_N)\,\df \tau$ and using $(a+b)^2 \le 2a^2 + 2b^2$ along with Cauchy-Schwarz's inequality, we get
	\begin{equation*}  
		|v(0, x'', x_N)|^2 \le 2|v(s, x'', x_N)|^2 + 2x_N\int_0^{x_N} |\pt_{x_1}v(\tau, x'', x_N)|^2 \, \df \tau.
	\end{equation*}
	Integrating with respect to $s$ over $(0, x_N)$ and dividing by $x_N$ yields
	\begin{equation*}  
		|v(0, x'', x_N)|^2 \le 2x_N^{-1}\int_0^{x_N} |v(s, x'', x_N)|^2 \, \df s + 2x_N\int_0^{x_N} |\pt_{x_1}v(\tau, x'', x_N)|^2 \, \df \tau.
	\end{equation*}
	Integrating this inequality with respect to $(x'', x_N)$ over $(0,1)^{N-2} \ts (0,1)$ and using $I \le 8E$, we deduce that
	\begin{equation*}
		\int_{(0,1)^{N-2}} \int_0^1 |v(0, x'', x_N)|^2 \, \df x_N \, \df x'' \le 2I + 2E \le 18E \le 18\int_\Om x_N |\nabla(\zeta u)|^2 \, \df x \le C\|u\|_{H^1(\Om;w)}^2,
	\end{equation*}
	where we used $|\nabla(\zeta u)|^2 \le 2\zeta^2|\nabla u|^2 + 2|\zeta'|^2 u^2$ and $x_N \le 1$ on $\Om$. Since $u = v$ on $\Ga_1^0 \cap \{x_N < \f{1}{2}\}$, this gives
	\begin{equation*}
		\int_{\Ga_1^0 \cap \{x_N < \f{1}{2}\}} u^2 \, \df S \le C\|u\|_{H^1(\Om;w)}^2.
	\end{equation*}
	On the other hand, on the upper subdomain $\Om_+ = (0,1)^{N-1} \ts (\f{1}{4}, 1)$, the weight satisfies $w(x) = x_N \ge \f{1}{4}$, so $\|u\|_{H^1(\Om_+)} \le 2\|u\|_{H^1(\Om;w)}$. By the standard trace theorem on $\Om_+$, we have
	\begin{equation*}
		\int_{\Ga_1^0 \cap \{x_N > \f{1}{2}\}} u^2 \, \df S + \int_{\Ga_N^1} u^2 \, \df S \le C\|u\|_{H^1(\Om_+)}^2 \le C\|u\|_{H^1(\Om;w)}^2.
	\end{equation*}
	Combining the above two estimates yields $\|u\|_{L^2(\Ga_1^0 \cup \Ga_N^1)} \le C\|u\|_{H^1(\Om;w)}$.
	
	{\it Step 2}. Estimate on the remaining faces of $\Ga$.
	
	By reflection across $x_1 = \f{1}{2}$, i.e., applying the estimate on $\Ga_1^0$ from Step 1 to $\wt u(x_1, x'', x_N) = u(1 - x_1, x'', x_N) \in C^\iy(\ol\Om)$, we obtain $\|u\|_{L^2(\Ga_1^1)} \le C\|u\|_{H^1(\Om;w)}$. Furthermore, for each $i \in \{2, \ldots, N-1\}$ and $j \in \{0,1\}$, swapping the coordinates $x_1$ and $x_i$ (and reflecting across $x_i = \f{1}{2}$ when $j=1$) in the argument of Step 1 yields
	\begin{equation*}
		\|u\|_{L^2(\Ga_i^j)} \le C\|u\|_{H^1(\Om;w)}.
	\end{equation*}
	
	Summing the estimates over all faces $\Ga_i^j$ ($i \in \{1, \ldots, N-1\}$, $j \in \{0,1\}$) and $\Ga_N^1$, we conclude that $\|Tu\|_{L^2(\Ga)} \le C\|u\|_{H^1(\Om;w)}$. This completes the proof.
\end{proof}

\begin{remark}\label{12.02.R2}
Lemma~\ref{12.02.L1} does not hold for $\al \in (1,2)$. 
	
To see this, fix $\be \in (\f{1}{2}, \f{\al}{2})$. Choose $\phi \in C^\iy([0,+\iy))$ such that $\phi(0) = 1$ and $\supp \phi \s [0,2)$, and choose $\zeta \in C^\iy(\R)$ with $0 \le \zeta \le 1$ such that $\zeta = 1$ on $(-\iy, \f{1}{8})$ and $\zeta = 0$ on $(\f{1}{4}, +\iy)$. Define
	\begin{equation}\label{12.02.1}
		u(x) = \zeta(x_N) x_N^{-\be} \phi(x_1 x_N^{-1}), \quad x = (x_1, \ldots, x_N) \in \Om.
	\end{equation}
Then $\supp u \s \{x \in \ol\Om \colon x_1 \le 2x_N,\ x_N \le \f{1}{4}\}$, and direct differentiation gives $|u(x)| \le C x_N^{-\be}$ and $|\nabla u(x)| \le C x_N^{-\be-1}$ for all $x \in \Om$. Integrating over $(x_2, \ldots, x_{N-1}) \in (0,1)^{N-2}$ (which yields a unit factor) and over $x_1 \in (0, 2x_N)$, we obtain
\begin{equation*}
		\int_\Om |u|^2 \, \df x \le C\int_0^{\f{1}{4}} x_N^{1-2\be} \, \df x_N < +\iy, \quad \int_\Om x_N^\al |\nabla u|^2 \, \df x \le C\int_0^{\f{1}{4}} x_N^{\al-2\be-1} \, \df x_N < +\iy,
	\end{equation*}
since $1 - 2\be > -1$ (as $\be < \f{\al}{2} < 1$) and $\al - 2\be - 1 > -1$ (as $\be < \f{\al}{2}$). 
	
	To verify that $u \in H^1(\Om;w)$, for each $\de \in (0, \f{1}{16})$, choose $\theta_\de \in C^\iy(\R)$ with $0 \le \theta_\de \le 1$ such that $\theta_\de = 0$ on $(-\iy, \de)$, $\theta_\de = 1$ on $(2\de, +\iy)$, and $|\theta_\de'| \le C\de^{-1}$ for some constant $C > 0$ independent of $\de$. Then $\theta_\de u \in C^\iy(\ol\Om)$, and
	\begin{equation*}
		\|\theta_\de u - u\|_{H^1(\Om;w)}^2 \le C\left(\de^{2-2\be} + \de^{\al-2\be}\right) \ra 0  \text{ as } \de \ra 0^+,
	\end{equation*}
	because $\be < \f{\al}{2} < 1$. Hence $u \in H^1(\Om;w)$.
	
	On the other hand, on $\Ga_1^0 \cap \{x_N > \eta\}$ for any $\eta \in (0, \f{1}{8})$, the weight $w(x) = x_N^\al$ is uniformly positive and $u = \theta_\de u$ for $0 < \de < \f{\eta}{2}$, so the local trace from Lemma~\ref{10.05.L1} satisfies $T^\eta u(0, x'', x_N) = u(0, x'', x_N) = \zeta(x_N)x_N^{-\be}$ for a.e.~$(x'', x_N) \in (0,1)^{N-2} \ts (\eta, 1)$ (where $x'' = (x_2, \ldots, x_{N-1})$, omitted if $N=2$). Since $\be > \f{1}{2}$, we obtain
	\begin{equation*}
		\sup_{\eta \in (0, \f{1}{8})} \|T^\eta u\|_{L^2(\Ga \cap \{x_N > \eta\})}^2 \ge \int_{(0,1)^{N-2}} \int_0^{\f{1}{8}} x_N^{-2\be} \, \df x_N \, \df x'' = \int_0^{\f{1}{8}} x_N^{-2\be} \, \df x_N = +\iy,
	\end{equation*}
	and similarly, $\|(\theta_\de u)|_\Ga\|_{L^2(\Ga)}^2 \ge \int_{2\de}^{\f{1}{8}} x_N^{-2\be} \, \df x_N \ra +\iy$ as $\de \ra 0^+$. This shows that $u$ does not admit a trace in $L^2(\Ga)$ and the trace inequality in Lemma~\ref{12.02.L1} fails for $\al \in (1,2)$.
\end{remark}

\subsection{Trace zero}\label{S2.3}

Now, define
\begin{equation*}
	\mcD_N (\ol\Om) = \left\{ u \in C^\iy(\ol\Om) \colon
	\begin{array}{l}
		\text{for each } \e \in (0,\f{1}{4}), \text{ there exists } \de = \de(u,\e) \in (0, \f{1}{4}) \text{ such that} \\
		(\supp u) \cap \{x=(x_1,\ldots,x_N) \in \ol\Om \colon x_N \ge \e\} \\
		\s [\de, 1-\de]^{N-1} \ts [\e, 1-\de]
	\end{array}
	\right\},
\end{equation*}
and let $V $ denote the closure of $\mcD_N (\ol\Om)$ in $H^1(\Om;w)$, i.e.,
\begin{equation*}
	V  = \ol{\mcD_N (\ol\Om)}^{\,\|\cdot\|_{H^1(\Om;w)}}.
\end{equation*}
Denote by $V'$ the dual space of $V$ with respect to the pivot space $L^2(\Om)$. 

\begin{remark}\label{12.02.R1}
	We have
	\[
	\mathcal D_N(\overline\Omega)
	=\{u\in C^\infty(\overline\Omega):
	\operatorname{supp}u\cap\Gamma=\varnothing\}.
	\]
One inclusion follows directly from the definition. Conversely, suppose that $\operatorname{supp}u\cap\Gamma=\varnothing$. For each $\varepsilon\in(0,1/4)$, the set
	\[
	K_\varepsilon
	=\operatorname{supp}u\cap\{x_N\ge\varepsilon\}
	\]
is compact and disjoint from the lateral and top faces. If nonempty, it has positive distance from each of these faces. Thus some $\eta\in(0,1/4)$ satisfies
	\[
	K_\varepsilon
	\subset[\eta,1-\eta]^{N-1}
	\times[\varepsilon,1-\eta].
	\]
If $K_\varepsilon=\varnothing$, any such $\eta$ works. This is the defining support condition.
\end{remark}

\begin{lemma}\label{12.01.L2}
	The space $\mcD(\Om)$ is dense in $V $.
\end{lemma}

\begin{proof}
	Since $\mcD(\Om) \s \mcD_N (\ol\Om)$ and $V $ is the closure of $\mcD_N (\ol\Om)$ in $H^1(\Om;w)$, it suffices to show that for every $u \in \mcD_N (\ol\Om)$, there exists a sequence $\{u_n\}_{n=2}^\iy \s \mcD(\Om)$ such that $u_n \to u$ in $H^1(\Om;w)$ as $n \to \iy$.
	
Let $u \in \mcD_N (\ol\Om)$ be fixed. Set $x' = (x_1, \ldots, x_{N-1})$ and $C_{N-1} = (0,1)^{N-1}$. For each $\de \in (0, \f{1}{4})$, when $\al \in (1, 2)$, define a Lipschitz cut-off function 
	\begin{equation*}
		\zeta_\de(x_N) =
		\begin{cases}
			0, & x_N \in (0, \de], \\
			\de^{-1}(x_N - \de), & x_N \in (\de, 2\de), \\
			1, & x_N \in [2\de, 1).
		\end{cases}
	\end{equation*}
By the definition of $\mcD_N (\ol\Om)$ (applied with $\e = \f{\de}{2}$), $\supp(\zeta_\de u)$ is a compact subset of $\Om$, so $\zeta_\de u \in C_0^{0,1}(\Om) \s H_0^1(\Om)$. Using $\nabla(\zeta_\de u - u) = (\zeta_\de - 1)\nabla u + u\nabla\zeta_\de$ and $(a+b)^2 \le 2a^2 + 2b^2$, we have
	\begin{equation*}
		\begin{split} 
			\|\zeta_\de u - u\|_{H^1(\Om;w)}^2
			&\le \int_\Om (1 - \zeta_\de)^2 u^2 \, \df x + 2\int_\Om (1 - \zeta_\de)^2 |\nabla u|^2 w \, \df x + 2\int_\Om |\zeta_\de'|^2 u^2 w \, \df x \\
			&\le 2\int_{C_{N-1}} \int_0^{2\de} \left(u^2 + |\nabla u|^2 w\right) \df x_N \, \df x' + 2\|u\|_{L^\iy(\Om)}^2 \de^{-2} \int_\de^{2\de} x_N^\al \, \df x_N \\
			&\le 2\int_{C_{N-1}} \int_0^{2\de} \left(u^2 + |\nabla u|^2 w\right) \df x_N \, \df x' + C\|u\|_{L^\iy(\Om)}^2 \de^{\al-1} \to 0 \text{ as } \de \to 0^+,
		\end{split} 
	\end{equation*}
where $C=2(2^{\alpha+1}-1)/(\alpha+1)$ and we used $\alpha>1$.
	
When $\al = 1$, for each $\de \in (0, \f{1}{4})$, we define a logarithmic cut-off function 
	\begin{equation*}
		\zeta_\de(x_N) =
		\begin{cases}
			0, & x_N \in (0, \de^2], \\
			\f{\log x_N - 2\log \de}{-\log \de}, & x_N \in (\de^2, \de), \\
			1, & x_N \in [\de, 1).
		\end{cases}
	\end{equation*}
	By the definition of $\mcD_N (\ol\Om)$ (with $\e = \f{\de^2}{2}$), we again have $\zeta_\de u \in C_0^{0,1}(\Om) \s H_0^1(\Om)$. Noting that $|\zeta_\de'(x_N)| = \f{1}{x_N |\log \de|}$ for $x_N \in (\de^2, \de)$, we obtain
	\begin{equation*}
		\begin{split}
			\|\zeta_\de u - u\|_{H^1(\Om;w)}^2
			&\le \int_\Om (1 - \zeta_\de)^2 u^2 \, \df x + 2\int_\Om (1 - \zeta_\de)^2 |\nabla u|^2 w \, \df x + 2\int_\Om |\zeta_\de'|^2 u^2 x_N \, \df x \\
			&\le 2\int_{C_{N-1}} \int_0^\de \left(u^2 + |\nabla u|^2 x_N\right) \df x_N \, \df x' + \f{2\|u\|_{L^\iy(\Om)}^2}{(\log \de)^2} \int_{\de^2}^\de \f{1}{x_N} \, \df x_N \\
			&= 2\int_{C_{N-1}} \int_0^\de \left(u^2 + |\nabla u|^2 x_N\right) \df x_N \, \df x' + \f{2\|u\|_{L^\iy(\Om)}^2}{|\log \de|} \to 0 \text{ as } \de \to 0^+.
		\end{split}
	\end{equation*}
	
	Finally, for each integer $n \ge 2$, choose $\de_n \in (0, \f{1}{4})$ sufficiently small such that $\|\zeta_{\de_n} u - u\|_{H^1(\Om;w)} < \f{1}{2n}$. Since $\zeta_{\de_n} u \in C_0^{0,1}(\Om) \s H_0^1(\Om)$ has compact support in $\Om$, by standard mollification there exists $u_n \in \mcD(\Om)$ such that $\|u_n - \zeta_{\de_n} u\|_{H^1(\Om)} < \f{1}{2n}$. Because $w(x) = x_N^\al \le 1$ on $\Om$, we have $\|u_n - \zeta_{\de_n} u\|_{H^1(\Om;w)} \le \|u_n - \zeta_{\de_n} u\|_{H^1(\Om)} < \f{1}{2n}$, and hence
	\begin{equation*}
		\|u_n - u\|_{H^1(\Om;w)} \le \|u_n - \zeta_{\de_n} u\|_{H^1(\Om;w)} + \|\zeta_{\de_n} u - u\|_{H^1(\Om;w)} < \f{1}{n} \to 0  \text{ as } n \to \iy.
	\end{equation*}
	This completes the proof.
\end{proof}

\begin{lemma}\label{12.01.L4}
	Let $\al \in [1,2)$. Then 
	\begin{equation}\label{12.01.6}
		V  = \left\{ u \in H^1(\Om;w) \colon T^\de u = 0 \text{ a.e.~on } \Ga \cap \{x_N > \de\} \text{ for all } \de \in (0, \f{1}{4}) \right\}. 
	\end{equation}
\end{lemma}

\begin{proof}
	Denote the right-hand side of \eqref{12.01.6} by $\mcV $. 
	
	For any $u \in \mcD_N (\ol\Om)$ and $\de \in (0, \f{1}{4})$, we have $T^\de u = u|_{\Ga \cap \{x_N > \de\}} = 0$. By Lemma~\ref{10.05.L1} and the definition of $V $ as the closure of $\mcD_N (\ol\Om)$ in $H^1(\Om;w)$, we immediately obtain $V  \s \mcV $. 
	
	To prove the reverse inclusion, let $u \in \mcV $. For each $M > 0$, consider the truncation $u_M = \max\{-M, \min\{u, M\}\}$. By standard properties of weighted Sobolev spaces (see, e.g., \cite{Heinonen}), $u_M \in H^1(\Om;w) \cap L^\iy(\Om)$ and $u_M \ra u$ strongly in $H^1(\Om;w)$ as $M \ra \iy$. Moreover, taking a sequence $\{\vp_k\} \s C^\iy(\ol\Om)$ converging to $u$ in $H^1(\Om;w)$, the truncated functions $\max\{-M, \min\{\vp_k, M\}\}$ converge to $u_M$ in $H^1(\Om;w)$, and their traces on $\Ga \cap \{x_N > \de\}$ converge to $\max\{-M, \min\{T^\de u, M\}\} = 0$, so $u_M \in \mcV $ as well. Since $V $ is closed in $H^1(\Om;w)$, it suffices to show that $u_M \in V $ for every $M > 0$.
	
	Fix $M > 0$ and take the cut-off function $\zeta_\de = \zeta_\de(x_N)$ as in the proof of Lemma~\ref{12.01.L2}. Since $\zeta_\de$ vanishes for $x_N \le \de$ (or $x_N \le \de^2$ when $\al = 1$), the weight $w(x) = x_N^\al$ is uniformly positive on $\supp \zeta_\de$, which implies $\zeta_\de u_M \in H^1(\Om)$. Furthermore, since $T^\f{\de^2}{2} u_M = 0$ on $\Ga \cap \{x_N > \f{\de^2}{2}\}$ and $\zeta_\de = 0$ near $\Ga_N^0$, the classical trace of $\zeta_\de u_M$ vanishes on $\pt\Om = \Ga \cup \Ga_N^0$. Consequently, $\zeta_\de u_M \in H_0^1(\Om) \s V $. Because $u_M \in L^\iy(\Om)$, the exact same estimates as in the proof of Lemma~\ref{12.01.L2} yield $\zeta_\de u_M \ra u_M$ strongly in $H^1(\Om;w)$ as $\de \ra 0^+$. By the closedness of $V $, we deduce that $u_M \in V $, which completes the proof.
\end{proof}

\begin{remark}\label{12.02.R3}
	When $\al \in [1,2)$, functions in $V $ do not admit a well-defined classical trace on $\Ga_N^0$. 
	
	To see this, let $x' = (x_1, \ldots, x_{N-1}) \in C_{N-1} := (0,1)^{N-1}$ and choose $\vp \in C_0^\iy(C_{N-1})$ such that $\|\vp\|_{L^2(C_{N-1})} = 1$. For each $\de \in (0, \f{1}{4})$, by mollifying the cut-off functions $1 - \zeta_\de$ constructed in the proof of Lemma~\ref{12.01.L2} (namely, the linear cut-off for $\al \in (1,2)$ and the logarithmic cut-off for $\al = 1$), we can choose $\eta_\de = \eta_\de(x_N) \in C^\iy([0,1])$ satisfying
	\begin{equation*}
		\eta_\de = 1 \text{ near } x_N = 0, \quad \eta_\de = 0 \text{ near } x_N = 1, \quad \lim_{\de \ra 0^+} \left( \int_0^1 \eta_\de^2 \, \df x_N + \int_0^1 x_N^\al |\eta_\de'|^2 \, \df x_N \right) = 0.
	\end{equation*}
	Define $u_\de(x', x_N) = \vp(x')\eta_\de(x_N)$ for $(x', x_N) \in \ol\Om$. Clearly, $u_\de \in \mcD_N (\ol\Om) \s V $, and since $x_N^\al \le 1$ on $(0,1)$, we have
	\begin{equation*}
		\begin{split} 
		&\|u_\de\|_{H^1(\Om;w)}^2 \\
		&= \|\vp\|_{L^2(C_{N-1})}^2 \left( \int_0^1 \eta_\de^2 \, \df x_N + \int_0^1 x_N^\al |\eta_\de'|^2 \, \df x_N \right) + \|\nabla_{x'}\vp\|_{L^2(C_{N-1})}^2 \int_0^1 x_N^\al \eta_\de^2 \, \df x_N \ra 0
		\end{split} 
	\end{equation*}
	as $\de\ra 0^+$. 
	However, $u_\de(x', 0) = \vp(x')$ for all $x' \in C_{N-1}$, so $\|u_\de|_{\Ga_N^0}\|_{L^2(\Ga_N^0)} = \|\vp\|_{L^2(C_{N-1})} = 1$ for every $\de \in (0, \f{1}{4})$. Consequently, the trace operator cannot be continuously extended from $\mcD_N (\ol\Om)$ to $V $ on $\Ga_N^0$.
\end{remark}

\subsection{Hardy's inequality}\label{S2.4}
We also use the notation $H_\Ga^1(\Om;w) := V$.
\begin{lemma}[Hardy-type inequalities; see \cite{Araruna,Cannarsa,Yang11}]\label{01.28.L3}
	Let $\al \in [1, 2)$ and $w(x) = x_N^\al$.
	
	\noindent (i) If $\al \in (1, 2)$, then 
	\begin{equation*}
		\int_\Om x_N^{\al - 2} u^2 \, \df x \leq \f{4}{(\al-1)^2} \int_\Om x_N^\al \left|\f{\pt u}{\pt x_N}\right|^2 \, \df x, \text{ for all } u \in H_\Ga^1(\Om; w).
	\end{equation*}
	
	\noindent (ii) If $\al = 1$, then 
	\begin{equation*}
		\int_\Om u^2 \, \df x \leq 4 \int_\Om x_N \left|\f{\pt u}{\pt x_N}\right|^2 \, \df x, \text{ for all } u \in H_\Ga^1(\Om; w).
	\end{equation*}
	Moreover, for every $\beta > 0$ and $\lambda > 0$, there exists a constant $C(\beta, \lambda) > 0$ depending only on $\beta$ and $\lambda$ such that
	\begin{equation}\label{12.01.5}
		\begin{split}
			\lambda \int_\Om x_N^{-1+\beta} u^2 \, \df x 
			&\leq C \int_\Om x_N \left|\f{\pt u}{\pt x_N}\right|^2 \, \df x + C(\beta, \lambda) \int_\Om u^2 \, \df x \\
			&\leq C(\beta, \lambda) \int_\Om x_N \left|\f{\pt u}{\pt x_N}\right|^2 \, \df x, \text{ for all } u \in H_\Ga^1(\Om; w),
		\end{split}
	\end{equation}
	where $C > 0$ is an absolute constant. 
\end{lemma}

\begin{remark}\label{10.07.R1}
	From Lemma~\ref{01.28.L3} and the fact that $x_N^{2-\al} \leq 1$ on $\Om$ for $\al \in (1,2)$, we immediately obtain the weighted Poincar\'e inequality
	\begin{equation*}
		\begin{split}
			\int_\Om u^2 \, \df x 
			&\leq \begin{cases}
				\int_\Om x_N^{\al-2} u^2 \, \df x, &\text{if } \al \in (1,2), \\[2mm]
				\int_\Om u^2 \, \df x, &\text{if } \al = 1
			\end{cases} \\
			&\leq C_P \int_\Om x_N^\al \left|\f{\pt u}{\pt x_N}\right|^2 \df x \leq C_P \int_\Om w \nabla u \cdot \nabla u \, \df x, \text{ for all } u \in H_\Ga^1(\Om; w),
		\end{split}
	\end{equation*}
	where $C_P = \f{4}{(\al-1)^2}$ for $\al \in (1,2)$ and $C_P = 4$ for $\al = 1$. Consequently, we may equip $H_\Ga^1(\Om; w)$ with the equivalent inner product and norm, still denoted by
	\begin{equation*}
		(u, v)_{H_\Ga^1(\Om; w)} = \int_\Om w \nabla u \cdot \nabla v \, \df x, \quad \|u\|_{H_\Ga^1(\Om; w)} = \left((u, u)_{H_\Ga^1(\Om; w)}\right)^{\f{1}{2}},
	\end{equation*}
	which are equivalent to the original ones induced by \eqref{12.01.3}. Throughout the remainder of this paper, we will endow $H_\Ga^1(\Om; w)$ with this equivalent inner product and norm.
\end{remark}

\begin{lemma}[\cite{Araruna,Cannarsa,Yang11}]\label{12.01.L3}
	The embedding $V \hra L^2(\Om)$ is compact. 
\end{lemma}

\subsection{Green's formula and Neumann boundary condition}\label{S2.5} 

\begin{theorem}[Green's formula and Neumann boundary condition]\label{12.02.T1}
	Let $\al \in [1,2)$. For every $u \in H^2(\Om;w)$, the following assertions hold:
	
	\noindent (i) \textup{(Green's formula)} For all $v \in V $, we have
	\begin{equation}\label{12.02.2}
		\int_\Om (\mcA u) v \, \df x = \int_\Om w \nabla u \cdot \nabla v \, \df x.
	\end{equation}
	
	\noindent (ii) \textup{(Weighted Neumann boundary condition on $\Ga_N^0$)} The conormal derivative satisfies $\f{\pt u}{\pt \nu_w} := w \f{\pt u}{\pt \nu} = 0$ on $\Ga_N^0$ in the weak sense that
	\begin{equation}\label{12.02.3}
		\lim_{\de \ra 0^+} \int_{C_{N-1}} \de^\al \pt_{x_N} u(x', \de) \psi(x') \, \df x' = 0, \text{ for all } \psi \in C_0^\iy(C_{N-1}),
	\end{equation}
	where $C_{N-1} = (0,1)^{N-1}$ and $x' = (x_1, \ldots, x_{N-1})$.
\end{theorem}

\begin{proof}
	Let $u \in H^2(\Om;w)$. By definition, $u \in H^1(\Om;w)$ and $\mcA u = -\Div(w\nabla u) \in L^2(\Om)$. By the definition of the distributional divergence, we have
	\begin{equation*}
		\int_\Om w\nabla u \cdot \nabla v \, \df x = \int_\Om (\mcA u) v \, \df x, \text{ for all } v \in C_0^\iy(\Om).
	\end{equation*}
	Since $u \in H^1(\Om;w)$ and $\mcA u \in L^2(\Om)$, both sides are continuous linear functionals of $v$ with respect to the $H^1(\Om;w)$-norm. Applying the density of $\mcD(\Om) = C_0^\iy(\Om)$ in $V $ from Lemma~\ref{12.01.L2}, we immediately obtain \eqref{12.02.2}.
	
	Now, we prove \eqref{12.02.3}. Fix any $\psi \in C_0^\iy(C_{N-1})$ and choose a smooth open subdomain $U' \Subset C_{N-1}$ such that $\supp \psi \s U'$. Choose a cut-off function $\eta \in C^\iy([0,1])$ satisfying $\eta(x_N) = 1$ for $x_N \in [0, \f{1}{4}]$ and $\eta(x_N) = 0$ for $x_N \in [\f{1}{2}, 1]$. Define $v(x', x_N) = \psi(x')\eta(x_N)$ for $(x', x_N) \in \ol\Om$. Clearly, $\supp v \s \supp \psi \ts [0, \f{1}{2}] \s U' \ts [0, \f{3}{4}]$, so $(\supp v) \cap \Ga = \es$, which means $v \in \mcD_N (\ol\Om) \s V $ by Remark~\ref{12.02.R1}.
	
	Since the weight $w(x) = x_N^\al$ is smooth and uniformly positive on compact subsets of $\Om$, the equation $-\Div(w\nabla u) = \mcA u \in L^2(\Om)$ is uniformly elliptic in the interior of $\Om$. By standard interior elliptic regularity (which depends only on local interior smoothness and uniform ellipticity, independent of the Lipschitz boundary $\pt\Om$), we have $u \in H^2_{\mathrm{loc}}(\Om)$. In particular, for every $\de \in (0, \f{1}{4})$, the cylinder $U' \ts (\de, \f{3}{4})$ is compactly contained in $\Om$, so $u \in H^2(U' \ts (\de, \f{3}{4}))$ and its trace $\pt_{x_N}u(\cdot, \de) \in L^2(U')$ is well-defined. 
	
	Applying the divergence theorem on $U' \ts (\de, \f{3}{4})$ (noting that $v$ vanishes on $\pt(U' \ts (\de, \f{3}{4})) - (U' \ts \{\de\})$, $\eta(\de) = 1$, and the outward unit normal along $U' \ts \{\de\}$ is $\nu = (0, \ldots, 0, -1)$), we obtain
	\begin{equation*}
		\int_{U' \ts (\de, \f{3}{4})} (\mcA u) v \, \df x = \int_{U' \ts (\de, \f{3}{4})} w \nabla u \cdot \nabla v \, \df x + \int_{U'} \de^\al \pt_{x_N} u(x', \de) \psi(x') \, \df x'.
	\end{equation*}
	Since $\supp v \cap \Om_\de \s U' \ts (\de, \f{3}{4})$ (where $\Om_\de := C_{N-1} \ts (\de, 1)$) and $\supp \psi \s U'$, this can be rewritten as
	\begin{equation*}
		\int_{C_{N-1}} \de^\al \pt_{x_N} u(x', \de) \psi(x') \, \df x' = \int_{\Om_\de} (\mcA u) v \, \df x - \int_{\Om_\de} w \nabla u \cdot \nabla v \, \df x.
	\end{equation*}
	Since $(\mcA u) v \in L^1(\Om)$ and $w\nabla u \cdot \nabla v \in L^1(\Om)$, passing to the limit as $\de \ra 0^+$ via the dominated convergence theorem and combining with \eqref{12.02.2} yields
	\begin{equation*}
		\lim_{\de \ra 0^+} \int_{C_{N-1}} \de^\al \pt_{x_N} u(x', \de) \psi(x') \, \df x' = \int_\Om (\mcA u) v \, \df x - \int_\Om w \nabla u \cdot \nabla v \, \df x = 0.
	\end{equation*}
	This establishes \eqref{12.02.3} and completes the proof.
\end{proof}

\begin{remark}\label{12.02.R4}
	Theorem~\ref{12.02.T1} shows that in the strongly degenerate regime $\al \in [1,2)$, Green's formula holds without any boundary integral on $\Ga_N^0$, and the homogeneous weighted Neumann boundary condition $x_N^\al \f{\pt u}{\pt \nu} = 0$ on $\Ga_N^0$ is implicitly encoded in the space $H^2(\Om;w)$.
\end{remark}

\section{Application: Shape design}\label{S3}

Throughout this section, the case $\de = 0$ corresponds to the degenerate problem \eqref{01.08.1} on $\Om_0 := \Om$, $Q_0 := Q$, $w_0 := w$, and $\mcA_0 := \mcA$.

\subsection{Approximating problems}\label{S3.1}

For each $\de\in (0,\f{1}{4})$, we consider the following perturbed initial-boundary value problem:
\begin{equation}\label{10.30.1}
	\begin{cases}
		\pt_t y_\de - \Div(w_\de \nabla y_\de) = f_\de, & \text{in } Q_\de, \\
		\f{\pt y_\de}{\pt \nu} = 0, & \text{on } \Ga_N^\de \ts (0,T), \\
		y_\de = 0, & \text{on } (\pt\Om_\de - \Ga_N^\de) \ts (0,T), \\
		y_\de(0) = y_\de^0, & \text{in } \Om_\de,
	\end{cases}
\end{equation}
where $\Om_\de = (0,1)^{N-1} \ts (\de,1)$, $Q_\de = \Om_\de \ts (0,T)$, $\Ga_N^\de = [0,1]^{N-1} \ts \{\de\}$, $w_\de = w|_{\Om_\de}$, $f_\de \in L^2(Q_\de)$, and $y_\de^0 \in L^2(\Om_\de)$. We denote $\mcA_\de u = -\Div(w_\de \nabla u)$ in $\Om_\de$.

Now, for $\de \in (0,\f{1}{4})$, we define
\begin{equation*}
	V_\de = \ol{\mcD_N(\ol\Om_\de)}^{\,\|\cdot\|_{H^1(\Om_\de;w_\de)}},
\end{equation*}
where
\begin{equation*}
	\mcD_N(\ol\Om_\de) = \left\{ u \in C^\iy(\ol\Om_\de) \colon
	\begin{array}{lll}
		\text{there exists } \e \in \left(0,\f{1}{4}\right) \text{ such that}\\
		\supp u \s [\e,1-\e]^{N-1} \ts [\de,1-\e] 
	\end{array}\!\right\}
\end{equation*}
and
\begin{equation*}
	H^1(\Om_\de; w_\de) = \left\{ u \in L^2(\Om_\de) \colon \int_{\Om_\de} w_\de |\nabla u|^2 \, \df x + \int_{\Om_\de} u^2 \, \df x < +\iy \right\},
\end{equation*}
and for $\de = 0$ we adopt the convention $V_0 = V$. For every $\de \in [0,\f{1}{4})$, we denote by $V_\de'$ the dual space of $V_\de$ with respect to the pivot space $L^2(\Om_\de)$. Furthermore, for $\de \in (0,\f{1}{4})$, we define
\begin{equation*}
	H^2(\Om_\de; w_\de) = \left\{ u \in H^1(\Om_\de; w_\de) \colon \mcA_\de u \in L^2(\Om_\de) \text{ in } \mcD'(\Om_\de) \right\},
\end{equation*}
endowed with the inner product and norm
\begin{equation*}
	(u,v)_{H^2(\Om_\de;w_\de)} = (u,v)_{H^1(\Om_\de;w_\de)} + (\mcA_\de u, \mcA_\de v)_{L^2(\Om_\de)}, \qquad \|u\|_{H^2(\Om_\de;w_\de)} = (u,u)_{H^2(\Om_\de;w_\de)}^{\f{1}{2}}.
\end{equation*}

\begin{lemma}[Uniform weighted Poincar\'e inequality]\label{11.04.L1}
	Let $\al \in [1,2)$ and $\de \in (0,\f{1}{4})$. Then
	\begin{equation*}
		\int_{\Om_\de} u^2 \, \df x \leq C_P \int_{\Om_\de} w_\de \left|\f{\pt u}{\pt x_N}\right|^2 \df x
	\end{equation*}
	for all $u \in V_\de $, where, throughout this section, we take
	\[
	C_P = \begin{cases}
		8, & \al = 1, \\
		\f{4}{(\al-1)^2}, & \al \in (1,2).
	\end{cases}
	\]
This constant is independent of $\de$ and is also valid for $\de=0$ by Remark~\ref{10.07.R1}.
\end{lemma}

\begin{proof}
	First, consider the case $\al = 1$. Let $u \in V_\de $. Since $0 < x_N - \de < 1$ on $\Om_\de$, we have
	\begin{equation*}
		\int_{\Om_\de} (x_N - \de) u^2 \, \df x \leq \int_{\Om_\de} u^2 \, \df x
	\end{equation*}
	and
	\begin{equation*}
		\begin{split}
			\int_{\Om_\de} \left|\nabla \big[(x_N - \de) u^2\big]\right| \df x
			&\leq C \int_{\Om_\de} u^2 \, \df x + C \int_{\Om_\de} (x_N - \de) |\nabla u|^2 \, \df x \\
			&\leq C \int_{\Om_\de} u^2 \, \df x + C \int_{\Om_\de} x_N |\nabla u|^2 \, \df x < +\iy.
		\end{split}
	\end{equation*}
	Since $\mcD_N(\ol\Om_\de)$ is dense in $V_\de $, $(x_N - \de) u^2 = 0$ on $\Ga_N^\de$, and $u = 0$ on $\pt\Om_\de - \Ga_N^\de$, it follows that $(x_N - \de) u^2 \in W_0^{1,1}(\Om_\de)$. Integrating by parts and applying Young's inequality, we obtain
	\begin{equation*}
		\begin{split}
			\int_{\Om_\de} u^2 \, \df x
			&= \int_{\Om_\de} \f{\pt (x_N - \de)}{\pt x_N} u^2 \, \df x = \int_{\Om_\de} \f{\pt}{\pt x_N} \big[(x_N - \de) u^2\big] \, \df x - 2 \int_{\Om_\de} (x_N - \de) u \f{\pt u}{\pt x_N} \, \df x \\
			&\leq \f{1}{2} \int_{\Om_\de} (x_N - \de) u^2 \, \df x + 4 \int_{\Om_\de} (x_N - \de) \left|\f{\pt u}{\pt x_N}\right|^2 \df x \\
			&\leq \f{1}{2} \int_{\Om_\de} u^2 \, \df x + 4 \int_{\Om_\de} x_N \left|\f{\pt u}{\pt x_N}\right|^2 \df x,
		\end{split}
	\end{equation*}
	which implies
	\begin{equation*}
		\int_{\Om_\de} u^2 \, \df x \leq 8 \int_{\Om_\de} w_\de \left|\f{\pt u}{\pt x_N}\right|^2 \df x.
	\end{equation*}
	
	For the case $\al \in (1,2)$, applying the same integration by parts argument to $(x_N - \de)^{\al - 1} u^2 \in W_0^{1,1}(\Om_\de)$ yields
	\begin{equation*}
		\begin{split} 
		\int_{\Om_\de} u^2 \, \df x \leq \int_{\Om_\de} (x_N - \de)^{\al - 2} u^2 \, \df x 
		&\leq \f{4}{(\al - 1)^2} \int_{\Om_\de} (x_N - \de)^\al \left|\f{\pt u}{\pt x_N}\right|^2 \df x \\
		&\leq \f{4}{(\al - 1)^2} \int_{\Om_\de} w_\de \left|\f{\pt u}{\pt x_N}\right|^2 \df x,
		\end{split} 
	\end{equation*}
	where we used $(x_N - \de)^{2-\al} \leq 1$ and $(x_N - \de)^\al \leq x_N^\al = w_\de$ on $\Om_\de$. This completes the proof.
\end{proof}

\begin{remark}\label{11.02.R1}
\textup{(a)} By Lemma~\ref{11.04.L1}, the space $V_\delta$ is a Hilbert space for the equivalent inner product
\[
(u,v)_{V_\delta}
=\int_{\Omega_\delta}w_\delta\nabla u\cdot\nabla v\,dx.
\]
On the full space $H^2(\Omega_\delta;w_\delta)$, we retain the graph inner product
\[
(u,v)_{H^2(\Omega_\delta;w_\delta)}
=(u,v)_{H^1(\Omega_\delta;w_\delta)}
+(\mathcal A_\delta u,\mathcal A_\delta v)_{L^2(\Omega_\delta)}.
\]
This graph space is Hilbert. On its closed subspace
$V_\delta\cap H^2(\Omega_\delta;w_\delta)$, the expression
\[
\int_{\Omega_\delta}w_\delta\nabla u\cdot\nabla v\,dx
+(\mathcal A_\delta u,\mathcal A_\delta v)_{L^2(\Omega_\delta)}
\]
is an equivalent inner product, by the uniform Poincar\'e inequality.

\textup{(b)} For every $\de \in (0,\f{1}{4})$, since $w_\de(x) = x_N^\al \ge \de^\al > 0$ on $\Om_\de$, we have the continuous inclusion $V_\de  \s H^1(\Om_\de)$, and hence the embedding $V_\de  \hra L^2(\Om_\de)$ is compact by the classical Rellich-Kondrachov theorem.
\end{remark}

\subsection{Spectrum}\label{S3.2}
For $\delta\in[0,1/4)$, set $H_\delta=L^2(\Omega_\delta)$ and recall that $V_0=V$. Consider the form
\[
a_\delta(u,v)
=\int_{\Omega_\delta}w_\delta\nabla u\cdot\nabla v\,dx,
\qquad u,v\in V_\delta.
\]
It is densely defined, symmetric, and closed on $H_\delta$. The Poincar\'e inequalities give $a_\delta(u,u)\ge C_P^{-1}\|u\|_{H_\delta}^2$ with a common constant independent of $\delta$. Define the associated operator by
\[
\begin{split}
	D(\mathcal A_\delta)
	&=\{u\in V_\delta:\ \text{there exists }g\in H_\delta
	\text{ such that }a_\delta(u,v)=(g,v)_{H_\delta}
	\text{ for every }v\in V_\delta\},\\
	\mathcal A_\delta u&=g .
\end{split}
\]
The function $g$ is unique since $V_\delta$ is dense in $H_\delta$. Testing with $C_c^\infty(\Omega_\delta)$ shows that $g=-\operatorname{div}(w_\delta\nabla u)$ in distributions.

\begin{remark}\label{12.09.R1}
For $\delta=0$, Theorem \ref{12.02.T1}(i) gives
	\[
	D(\mathcal A_0)=V\cap H^2(\Omega;w).
	\]
Its elements satisfy the zero conormal condition on $\Gamma_N^0$ in the sense of Theorem~\ref{12.02.T1}(ii). For $\delta>0$ and $u\in V_\delta\cap H^2(\Omega_\delta;w_\delta)$, the condition $w_\delta\partial_\nu u=0$ on $\Gamma_N^\delta$ is understood weakly as
	\[
	a_\delta(u,v)
	=(-\operatorname{div}(w_\delta\nabla u),v)_{H_\delta}
	\quad\text{for every }v\in V_\delta.
	\]
Thus $D(\mathcal A_\delta)$ is the graph domain with zero Dirichlet data on the other faces and this weak Neumann condition on the bottom face.
\end{remark}

The representation theorem for closed symmetric forms shows that $\mathcal A_\delta$ is positive and self-adjoint. By Lemma \ref{12.01.L3} when $\delta=0$, and Remark \ref{11.02.R1}(b) when $\delta>0$, the embedding $V_\delta\hookrightarrow H_\delta$ is compact. The resolvent is therefore compact. Consequently, $\mcA_\de$ admits a discrete point spectrum consisting of positive eigenvalues (counted with multiplicity)
\begin{equation*}
	0 < \la_1^\de \leq \la_2^\de \leq \la_3^\de \leq \cdots, \qquad \la_n^\de \ra +\iy  \text{ as } n \ra \iy,
\end{equation*}
satisfying the uniform lower bound $\la_1^\de \geq C_P^{-1}$, where $C_P = C(\al) > 0$ is the uniform Poincar\'e constant from Lemma~\ref{11.04.L1} (and Remark~\ref{10.07.R1}). Moreover, let $\{\Phi_n^\de\}_{n \in \N^*}$ denote a corresponding orthonormal basis of $L^2(\Om_\de)$ consisting of eigenfunctions of $\mcA_\de$; that is, for each $n \in \N^*$, the eigenpair $(\la_n^\de, \Phi_n^\de)$ satisfies
\begin{equation}\label{12.09.1}
	\begin{cases}
		\mcA_\de \Phi_n^\de = \la_n^\de \Phi_n^\de, & \text{in } \Om_\de, \\
		\Phi_n^\de = 0, & \text{on } \pt\Om_\de - \Ga_N^\de, \\
		w_\de \f{\pt \Phi_n^\de}{\pt \nu} = 0, & \text{on } \Ga_N^\de,
	\end{cases}
\end{equation}
where for $\de = 0$ the conormal boundary condition on $\Ga_N^0$ is understood in the weak sense of Theorem~\ref{12.02.T1} \textup{(ii)}.

Let $\de \in [0,\f{1}{4})$ and $\theta \geq 0$. We define the fractional power domain
\begin{equation*}
	D(\mcA_\de^\theta) = \left\{ u \in L^2(\Om_\de) \colon \sum_{n=1}^\iy (\la_n^\de)^{2\theta} (u, \Phi_n^\de)_{L^2(\Om_\de)}^2 < +\iy \right\}, 
\end{equation*}
equipped with the inner product and norm
\begin{equation*}
	(u,v)_{D(\mcA_\de^\theta)} = \sum_{n=1}^\iy (\la_n^\de)^{2\theta} (u, \Phi_n^\de)_{L^2(\Om_\de)} (v, \Phi_n^\de)_{L^2(\Om_\de)}, \quad \|u\|_{D(\mcA_\de^\theta)} = (u,u)_{D(\mcA_\de^\theta)}^{\f{1}{2}}. 
\end{equation*}
Then $\mcA_\de \colon D(\mcA_\de^{\theta+1}) \ra D(\mcA_\de^\theta)$ is an isometric isomorphism. Moreover, we have the identifications $D(\mcA_\de^0) = L^2(\Om_\de)$, $D(\mcA_\de^1) = D(\mcA_\de)$, and
\begin{equation*}
	D(\mcA_0^{\f{1}{2}}) = H_\Ga^1(\Om_0;w_0), \quad D(\mcA_\de^{\f{1}{2}}) = V_\de  \text{ for } \de \in \left(0,\f{1}{4}\right),
\end{equation*}
with equality of inner products and norms (when $H_\Ga^1(\Om_0;w_0)$ and $V_\de $ are endowed with their equivalent gradient inner products).

\subsection{Weak solutions}\label{S3.3}

Let $\de \in [0,\f{1}{4})$. Define the bilinear form
\begin{equation*}
	a_\de(u,v) = \int_{\Om_\de} w_\de \nabla u \cdot \nabla v \, \df x, \mbox{ for all } u, v \in V_\de.
\end{equation*}

\begin{definition}\label{12.09.D1}
	Let $\de \in [0,\f{1}{4})$ and $\al \in [1,2)$. A function
	\begin{equation*}
		y_\de \in L^2(0,T; V_\de)  \text{ with }  \pt_t y_\de \in L^2(0,T; V_\de')
	\end{equation*}
	is called a weak solution of \eqref{10.30.1} (and of \eqref{01.08.1} when $\de = 0$) with respect to $(y_\de^0, f_\de)$ if:
	
	\textup{(i)} for every $v \in V_\de$ and a.e.~$t \in (0,T)$,
	\begin{equation*}
		\lg \pt_t y_\de(t), v \rg_{V_\de',\, V_\de} + a_\de(y_\de(t), v) = (f_\de(t), v)_{L^2(\Om_\de)};
	\end{equation*}
	
	\textup{(ii)} $y_\de(0) = y_\de^0$ in $L^2(\Om_\de)$ (understood in the sense of $C([0,T]; L^2(\Om_\de))$).
\end{definition}

\begin{theorem}\label{12.09.T1}
	Let $\al \in [1,2)$ and $\de \in [0,\f{1}{4})$. Assume that $y_\de^0 \in L^2(\Om_\de)$ and $f_\de \in L^2(Q_\de)$. Then there exists a unique weak solution $y_\de$ of \eqref{10.30.1} (and of \eqref{01.08.1} when $\de = 0$) with respect to $(y_\de^0, f_\de)$. Moreover,
	\begin{equation*}
		\begin{split}
			&\|y_\de\|_{L^\iy(0,T; L^2(\Om_\de))}^2 + \|y_\de\|_{L^2(0,T; V_\de)}^2 + \|\pt_t y_\de\|_{L^2(0,T; V_\de')}^2 \\
			&\leq C\left(\|y_\de^0\|_{L^2(\Om_\de)}^2 + \|f_\de\|_{L^2(Q_\de)}^2\right),
		\end{split}
	\end{equation*}
	where $C > 0$ depends only on $\al$ and $T$ (and is independent of $\de$).
\end{theorem}

We postpone the proof of this theorem to Section~\ref{SA}.

\begin{proposition}\label{12.10.P1}
	Let $\al\in [1,2)$ and $\de\in (0,\f{1}{4})$, and let $y_\de^0\in L^2(\Om_\de)$ and $f_\de\in L^2(Q_\de)$. Then
	\begin{equation*}
		y_\de\in L^2(0,T; V_\de)  \text{ with }  \pt_t y_\de\in L^2(0,T; V_\de')
	\end{equation*}
	is a weak solution of \eqref{10.30.1} if and only if $y_\de\in L^2(0,T; V_\de)$ satisfies
	\begin{equation}\label{12.10.4}
		-\iint_{Q_{\delta}} y_\de \pt_t\psi\df x\df t
		+\iint_{Q_{\delta}} w_\de \nabla y_\de\cdot \nabla\psi\df x\df t
		= \iint_{Q_{\delta}} f_\de \psi\df x\df t
		+\int_{\Om_\de} y_\de^0 \psi(0)\df x
	\end{equation}
	for all $\psi\in C^\iy([0,T]; \mcD_N(\ol\Om_\de))$ with $\psi(T)=0$.
\end{proposition}

We postpone the proof of this proposition to Section~\ref{SA}.

\begin{theorem}\label{12.10.T1}
	Let $\alpha \in [1,2)$ and $\delta \in \left(0, \frac{1}{4}\right)$, and let $y_\delta^0 \in V_\delta$ and $f_\delta \in L^2(Q_\delta)$. Then the weak solution $y_\delta$ of \eqref{10.30.1} satisfies
	\begin{equation*}
		y_\delta \in H^1\big(0,T; L^2(\Omega_\delta)\big)
		\cap L^\infty(0,T; V_\delta)
		\cap L^2\big(0,T; V_\delta \cap H^2(\Omega_\delta; w_\delta)\big),
	\end{equation*}
	with $-\Div(w_\delta \nabla y_\delta) \in L^2(Q_\delta)$, and there exists a constant $C > 0$, depending only on $\al$ and  $T$ (and independent of $\delta$), such that
	\begin{equation}\label{12.10.11}
		\begin{split}
			&\operatorname*{ess\,sup}_{t \in (0,T)} \|y_\delta(t)\|_{H^1(\Omega_\delta; w_\delta)}
			+ \|\partial_t y_\delta\|_{L^2(Q_\delta)}
			+ \|\Div(w_\delta \nabla y_\delta)\|_{L^2(Q_\delta)} \\
			&\leq C\left(\|y_\delta^0\|_{H^1(\Omega_\delta; w_\delta)} + \|f_\delta\|_{L^2(Q_\delta)}\right).
		\end{split}
	\end{equation}
\end{theorem}

We postpone the proof of this theorem to Section~\ref{SA}.

\subsection{Shape design}\label{S3.4}

We now establish convergence of the approximating solutions for initial data in the form domain $V$. This assumption provides the uniform $L^2$ estimates for the time derivatives used in the proof below. 

\begin{theorem}\label{11.04.T1}
Let $y^0 \in V$ and $f \in L^2(Q)$, and for each $\delta \in \left(0, \frac{1}{4}\right)$ let $y_\delta$ be the solution of \eqref{10.30.1} with data $y_\delta^0 = y^0|_{\Omega_\delta}$ and $f_\delta = f|_{Q_\delta}$. Then there exists a subsequence (still denoted by $y_\delta$) such that, for every $\gamma \in \left(0, \frac{1}{4}\right)$, the restrictions $y_\delta^\gamma := y_\delta|_{Q_\gamma}$ (defined for $0 < \delta \leq \gamma$) satisfy, as $\delta \to 0$,
	\begin{equation*}
		y_\delta^\gamma \ra y^\gamma  \text{ weakly in } H^1\big(0,T; L^2(\Omega_\gamma)\big)
		\cap L^2\big(0,T; V_\gamma \cap H^2(\Omega_\gamma; w_\gamma)\big),
	\end{equation*}
	where $y$ is the solution of \eqref{01.08.1} and $y^\gamma := y|_{Q_\gamma}$. Moreover, denoting by $\wt{y}_\delta$ the zero extension of $y_\delta$ to $Q$, we have
	\begin{equation*}
		\wt{y}_\delta \to y  \text{ strongly in } L^2(Q)  \text{ as } \delta \to 0.
	\end{equation*}
\end{theorem}

\begin{proof} 
	We split the proof into three steps.
	
	{\it Step 1}. Uniform estimates and diagonal extraction.
	
	Fix $\gamma \in \left(0, \frac{1}{4}\right)$. Since $y^0 \in V$ and $w_\delta|_{\Omega_\delta} = w|_{\Omega_\delta}$, we have $y_\delta^0 = y^0|_{\Omega_\delta} \in V_\delta$ with
	\begin{equation*}
		\|y_\delta^0\|_{H^1(\Omega_\delta; w_\delta)} \leq \|y^0\|_{H^1(\Omega; w)}.
	\end{equation*}
	Applying Theorem~\ref{12.10.T1} together with the continuous embedding $H^1(0,T; L^2(\Omega_\delta)) \hookrightarrow C([0,T]; L^2(\Omega_\delta))$, we obtain, for every $\delta \in (0, \gamma]$,
	\begin{equation*}
		\begin{split}
			&\sup_{t \in [0,T]} \|y_\delta(t)\|_{L^2(\Omega_\delta)}
			+ \|\partial_t y_\delta\|_{L^2(Q_\delta)}
			+ \|y_\delta\|_{L^2(0,T; V_\delta)}
			+ \|\Div(w_\delta \nabla y_\delta)\|_{L^2(Q_\delta)} \\
			&\leq C\left(\|y^0\|_{H^1(\Omega; w)} + \|f\|_{L^2(Q)}\right),
		\end{split}
	\end{equation*}
	where $C > 0$ depends only on $\alpha \in [1,2)$ (and is independent of $\delta$ and $T$). Since $Q_\gamma \subset Q_\delta$ and $w_\delta|_{\Omega_\gamma} = w_\gamma$, restricting to $Q_\gamma$ gives
	\begin{equation*}
		\begin{split}
			&\sup_{t \in [0,T]} \|y_\delta^\gamma(t)\|_{L^2(\Omega_\gamma)}
			+ \|\partial_t y_\delta^\gamma\|_{L^2(Q_\gamma)}
			+ \|y_\delta^\gamma\|_{L^2(0,T; V_\gamma)}
			+ \|\Div(w_\gamma \nabla y_\delta^\gamma)\|_{L^2(Q_\gamma)} \\
			&\leq C\left(\|y^0\|_{H^1(\Omega; w)} + \|f\|_{L^2(Q)}\right).
		\end{split}
	\end{equation*}
	In particular, $\{y_\delta^\gamma\}_{0 < \delta \leq \gamma}$ is bounded in $H^1(0,T; L^2(\Omega_\gamma)) \cap L^2(0,T; V_\gamma \cap H^2(\Omega_\gamma; w_\gamma))$.
	
	Set $\gamma_k := \frac{1}{4(k+1)}$ for $k \in \mathbb{N}^*$. By reflexivity on each $Q_{\gamma_k}$ and a Cantor diagonal argument, there exist a subsequence (still denoted by $y_\delta$) and functions $z^{\gamma_k}$ such that, for every $k \in \mathbb{N}^*$,
	\begin{equation}\label{11.05.1}
		y_\delta^{\gamma_k} \ra z^{\gamma_k}
		\quad \text{ weakly in } H^1\big(0,T; L^2(\Omega_{\gamma_k})\big)
		\cap L^2\big(0,T; V_{\gamma_k} \cap H^2(\Omega_{\gamma_k}; w_{\gamma_k})\big)  \text{ as } \delta \to 0.
	\end{equation}
	By uniqueness of weak limits, $z^{\gamma_{k+1}}|_{Q_{\gamma_k}} = z^{\gamma_k}$ for all $k \in \mathbb{N}^*$. For an arbitrary $\gamma \in \left(0, \frac{1}{4}\right)$, choose $k$ with $\gamma_k \leq \gamma$ and define $z^\gamma := z^{\gamma_k}|_{Q_\gamma}$. Then \eqref{11.05.1} holds with $\gamma$ in place of $\gamma_k$, and weak lower semicontinuity yields
	\begin{equation}\label{11.05.2}
		\begin{split}
			&\sup_{t \in [0,T]} \|z^\gamma(t)\|_{L^2(\Omega_\gamma)}
			+ \|\partial_t z^\gamma\|_{L^2(Q_\gamma)}
			+ \|z^\gamma\|_{L^2(0,T; V_\gamma)}
			+ \|\Div(w_\gamma \nabla z^\gamma)\|_{L^2(Q_\gamma)} \\
			&\leq C\left(\|y^0\|_{H^1(\Omega; w)} + \|f\|_{L^2(Q)}\right).
		\end{split}
	\end{equation}
	
Furthermore, let $\eta \in C^\infty([0,T])$ satisfy $\eta(T)=0$, and let $\phi \in C_c^\infty(\Omega_\gamma)$. Extend $\phi$ by zero to $\overline{\Omega}$ and set $\psi(x,t)=\eta(t)\phi(x)$. Then, for every $0<\delta\leq\gamma$,
\[
\psi|_{Q_\delta}
\in C^\infty([0,T];\mathcal D_N(\overline{\Omega}_\delta)).
\]
Proposition~\ref{12.10.P1} therefore gives
	\begin{equation*}
		-\iint_{Q_\delta} y_\delta \partial_t \psi \, dx \, dt
		+ \iint_{Q_\delta} w_\delta \nabla y_\delta \cdot \nabla \psi \, dx \, dt
		= \iint_{Q_\delta} f_\delta \psi \, dx \, dt
		+ \int_{\Omega_\delta} y_\delta^0 \psi(0) \, dx.
	\end{equation*}
	Because $\supp \psi(t) \Subset \Omega_\gamma$ and $w_\delta|_{\Omega_\gamma} = w_\gamma$, all integrals reduce to $Q_\gamma$ and $\Omega_\gamma$. Letting $\delta \to 0$ via \eqref{11.05.1}, we obtain
	\begin{equation*}
		-\iint_{Q_\gamma} z^\gamma \partial_t \psi \, dx \, dt
		+ \iint_{Q_\gamma} w_\gamma \nabla z^\gamma \cdot \nabla \psi \, dx \, dt
		= \iint_{Q_\gamma} f_\gamma \psi \, dx \, dt
		+ \int_{\Omega_\gamma} y_\gamma^0 \psi(0) \, dx.
	\end{equation*}
	Combined with $z^\gamma \in H^1(0,T; L^2(\Omega_\gamma)) \hookrightarrow C([0,T]; L^2(\Omega_\gamma))$ and $z^\gamma \in L^2(0,T; V_\gamma)$, this shows that
	\begin{equation}\label{11.05.3}
		\begin{cases}
			\partial_t z^\gamma - \Div(w_\gamma \nabla z^\gamma) = f_\gamma, & \text{in } Q_\gamma, \\
			z^\gamma = 0, & \text{on } (\partial\Omega_\gamma - \Gamma_N^\gamma) \times (0,T), \\
			z^\gamma(0) = y_\gamma^0, & \text{in } \Omega_\gamma,
		\end{cases}
	\end{equation}
	with no boundary condition imposed on $\Gamma_N^\gamma \times (0,T)$.
	
	{\it Step 2}. Identification of the limit.
	
	Since $z^{\gamma_1}|_{Q_{\gamma_2}} = z^{\gamma_2}$ whenever $0 < \gamma_1 \leq \gamma_2 < \frac{1}{4}$, there is a unique measurable function $z$ on $Q$ such that $z|_{Q_\gamma} = z^\gamma$ for every $\gamma \in \left(0, \frac{1}{4}\right)$. Letting $\gamma \downarrow 0$ in \eqref{11.05.2} by monotone convergence yields
	\begin{equation*}
		\begin{split}
			&\sup_{t \in [0,T]} \|z(t)\|_{L^2(\Omega)}
			+ \|\partial_t z\|_{L^2(Q)}
			+ \|z\|_{L^2(0,T; H^1(\Omega; w))}
			+ \|\Div(w \nabla z)\|_{L^2(Q)} \\
			&\leq C\left(\|y^0\|_{H^1(\Omega; w)} + \|f\|_{L^2(Q)}\right).
		\end{split}
	\end{equation*}
	In particular, $z \in H^1(0,T; L^2(\Omega)) \hookrightarrow C([0,T]; L^2(\Omega))$. Together with \eqref{11.05.3} and the boundary behavior on $\partial\Omega - \Gamma_N^0$, we deduce $z \in L^2(0,T; D(\mathcal{A})) \s  L^2(0,T; V)$ and
	\begin{equation}\label{11.06.1}
		\begin{cases}
			\partial_t z - \Div(w \nabla z) = f, & \text{in } Q, \\
			z = 0, & \text{on } (\partial\Omega - \Gamma_N^0) \times (0,T), \\
			z(0) = y^0, & \text{in } \Omega.
		\end{cases}
	\end{equation}
	Testing the first equation of \eqref{11.06.1} with any $v \in V$, we obtain, for a.e.~$t \in (0,T)$,
	\begin{equation*}
		\int_\Omega (\partial_t z) v \, dx
		+ \int_\Omega w \nabla z \cdot \nabla v \, dx
		= \int_\Omega f v \, dx.
	\end{equation*}
	Hence $z$ is a weak solution of \eqref{01.08.1} in the sense of Definition~\ref{12.09.D1}. By uniqueness (Theorem~\ref{12.09.T1}), $z = y$, so $z^\gamma = y^\gamma$ for all $\gamma \in \left(0, \frac{1}{4}\right)$.
	
	{\it Step 3}. Strong convergence in $L^2(Q)$.
	
Fix $\gamma \in \left(0, \frac{1}{4}\right)$. Since $w_\gamma$ is strictly positive on $\Omega_\gamma$, we have $V_\gamma \hookrightarrow H^1(\Omega_\gamma) \hookrightarrow\hookrightarrow L^2(\Omega_\gamma)$ compactly. By \eqref{11.05.1} and the Aubin-Lions lemma,
	\begin{equation}\label{11.06.2}
		\lim_{\delta \to 0} \|y_\delta^\gamma - y^\gamma\|_{L^2(Q_\gamma)} = 0.
	\end{equation}
To control the strip $Q_\delta - Q_\gamma = (0,1)^{N-1} \times (\delta, \gamma) \times (0,T)$, let $u \in \mathcal{D}_N(\overline{\Omega}_\delta)$ and write $x = (x', x_N) \in (0,1)^{N-1} \times (\delta, 1)$. Because $u(x', 1) = 0$, the fundamental theorem of calculus and the Cauchy-Schwarz inequality give, for every $x_N \in (\delta, \gamma)$,
	\begin{equation*} 
		|u(x', x_N)|
		\leq \int_{x_N}^1 |\partial_{x_N} u(x', s)| \, ds
		\leq \left(\int_{x_N}^1 w_\delta(x', s)^{-1} \, ds\right)^{\frac{1}{2}}
		\left(\int_\delta^1 w_\delta(x', s) |\partial_{x_N} u(x', s)|^2 \, ds\right)^{\frac{1}{2}}.
	\end{equation*}
Using $w_\delta(x', s) = s^\alpha$ with $\alpha \in [1,2)$, we estimate
\begin{equation*}
\int_{x_N}^1 w_\delta(x', s)^{-1} \, ds = \int_{x_N}^1 s^{-\alpha} \, ds
\leq \begin{cases}
	|\ln x_N|, & \alpha = 1, \\
	\dfrac{1}{\alpha - 1}\, x_N^{1-\alpha}, & \alpha \in (1,2).
	\end{cases}
\end{equation*}
Squaring, integrating $x_N$ over $(\delta, \gamma)$, and then integrating $x'$ over $(0,1)^{N-1}$ yields, by density of $\mathcal{D}_N(\overline{\Omega}_\delta)$ in $V_\delta$,
	\begin{equation*}
		\int_{\Omega_\delta -  \Omega_\gamma} |u(x)|^2 \, dx
		\leq C_\alpha \eta_\alpha(\gamma) \int_{\Omega_\delta} w_\delta |\nabla u|^2 \, dx,
		\qquad u \in V_\delta,
	\end{equation*}
	where $\eta_1(\gamma) := \int_0^\gamma |\ln s| \, ds = \gamma(1 - \ln\gamma)$ and $\eta_\alpha(\gamma) := \int_0^\gamma s^{1-\alpha} \, ds = \frac{\gamma^{2-\alpha}}{2-\alpha}$ for $\alpha \in (1,2)$; in both cases $\eta_\alpha(\gamma) \to 0$ as $\gamma \downarrow 0$. Applying this bound to $y_\delta(\cdot, t)$ and using Step~1 gives
	\begin{equation}\label{11.06.3}
		\|y_\delta\|_{L^2(Q_\delta - Q_\gamma)}^2
		\leq C_\alpha \eta_\alpha(\gamma) \|y_\delta\|_{L^2(0,T; V_\delta)}^2
		\leq C' \eta_\alpha(\gamma),
	\end{equation}
	with $C' > 0$ independent of $\delta$ and $\gamma$.
	
	Finally, for every $0 < \delta \leq \gamma$, the triangle inequality gives
	\begin{equation*}
		\|\wt y _\delta - y\|_{L^2(Q)}
		\leq \|y_\delta^\gamma - y^\gamma\|_{L^2(Q_\gamma)}
		+ \|y_\delta\|_{L^2(Q_\delta - Q_\gamma)}
		+ \|y\|_{L^2(Q - Q_\gamma)}.
	\end{equation*}
	Taking $\limsup_{\delta \to 0}$ via \eqref{11.06.2} and \eqref{11.06.3}, we obtain
	\begin{equation*}
		\limsup_{\delta \to 0} \|\wt y _\delta - y\|_{L^2(Q)}
		\leq (C' \eta_\alpha(\gamma))^{\frac{1}{2}} + \|y\|_{L^2(Q - Q_\gamma)}.
	\end{equation*}
Letting $\gamma\downarrow0$ in the preceding estimate gives $\widetilde y_\delta\to y$ strongly in $L^2(Q)$ along the extracted subsequence.

To establish convergence of the full family, consider any sequence $\{\delta_n\}\subset(0,1/4)$ with $\delta_n\to0$. The preceding argument provides a subsequence $\{\delta_{n_k}\}$ such that $\widetilde y_{\delta_{n_k}}\to y$ strongly in $L^2(Q)$. If the full family failed to converge to $y$, there would exist $\varepsilon_0>0$ and a sequence $\delta_n\to0$ such that
\[
\|\widetilde y_{\delta_n}-y\|_{L^2(Q)}
\geq\varepsilon_0
\qquad\text{for every }n.
\]
Applying the same extraction argument to this sequence gives a contradiction. Therefore, $\widetilde y_\delta\to y$ strongly in $L^2(Q)$ as $\delta\to0$. This completes the proof.
\end{proof}

\section{Appendix}\label{SA}

\begin{proof}[Proof of Theorem~\ref{12.09.T1}]
	We divide the proof into several steps. 
	
	{\it Step 1}. Galerkin approximation. 
	
Let $m \in \N^*$. For each $n \in \{1, \ldots, m\}$, define $f_{\de,n}^m(t) = (f_\de(t), \Phi_n^\de)_{L^2(\Om_\de)}$ for a.e.~$t \in (0,T)$, so that $f_{\de,n}^m \in L^2(0,T)$. Consider the functions
\begin{equation}\label{12.10.1}
y_\de^m(x,t) = \sum_{n=1}^m y_{\de,n}^m(t)\Phi_n^\de(x), \quad f_\de^m(x,t) = \sum_{n=1}^m f_{\de,n}^m(t)\Phi_n^\de(x), 
\end{equation}
where $\{y_{\de,n}^m\}_{n=1}^m \s H^1(0,T)$ is the unique solution of the linear ordinary differential equations
\begin{equation}\label{12.10.2}
(y_{\de,n}^m)'(t) + \la_n^\de y_{\de,n}^m(t) = f_{\de,n}^m(t), \quad n = 1, \ldots, m, 
\end{equation}
subject to the initial conditions
\begin{equation}\label{12.10.3}
	y_{\de,n}^m(0) = (y_\de^0, \Phi_{n}^\de)_{L^2(\Om_\de)}, \quad n = 1, \ldots, m. 
\end{equation}
Note that by Green's formula (see Theorem~\ref{12.02.T1}\textup{(i)} and the definition of $D(\mcA_\de)$) together with \eqref{12.09.1}, we have $a_\de(\Phi_k^\de, \Phi_n^\de) = (\mcA_\de \Phi_k^\de, \Phi_n^\de)_{L^2(\Om_\de)} = \la_n^\de \delta_{kn}$ (where $\delta_{kn}$ denotes the Kronecker delta). Consequently, \eqref{12.10.2} is equivalent to
\begin{equation}\label{12.10.5}
(\pt_t y_\de^m(t), \Phi_n^\de)_{L^2(\Om_\de)} + a_\de(y_\de^m(t), \Phi_n^\de) = (f_\de(t), \Phi_n^\de)_{L^2(\Om_\de)}, \quad n = 1, \ldots, m. 
\end{equation}

	{\it Step 2}. Energy estimates.
	
	Multiplying \eqref{12.10.5} by $y_{\de,n}^m(t)$ and summing over $n = 1, \ldots, m$, we obtain for a.e.~$t \in (0,T)$,
	\begin{equation*}
		\f{1}{2} \f{\df}{\df t} \|y_\de^m(t)\|_{L^2(\Om_\de)}^2 + a_\de(y_\de^m(t), y_\de^m(t)) = (f_\de(t), y_\de^m(t))_{L^2(\Om_\de)}.
	\end{equation*}
	Recall from Lemma~\ref{11.04.L1} (and Remark~\ref{10.07.R1} for $\de = 0$) that $\|u\|_{L^2(\Om_\de)}^2 \le C_P \, a_\de(u,u)$ for all $u \in V_\de $, where $C_P = C(\al) > 0$ is independent of $\de$. Applying Cauchy-Schwarz's and Young's inequalities to the right-hand side yields
	\begin{equation*}
		\begin{split}
			\left|(f_\de(t), y_\de^m(t))_{L^2(\Om_\de)}\right| 
			&\le \|f_\de(t)\|_{L^2(\Om_\de)} \|y_\de^m(t)\|_{L^2(\Om_\de)}\le \sqrt{C_P}\, \|f_\de(t)\|_{L^2(\Om_\de)} \big(a_\de(y_\de^m(t), y_\de^m(t))\big)^{\f{1}{2}} \\
			&\le \f{1}{2} a_\de(y_\de^m(t), y_\de^m(t)) + \f{C_P}{2} \|f_\de(t)\|_{L^2(\Om_\de)}^2.
		\end{split}
	\end{equation*}
	Combining the above two relations, we deduce that
	\begin{equation*}
		\f{\df}{\df t} \|y_\de^m(t)\|_{L^2(\Om_\de)}^2 + a_\de(y_\de^m(t), y_\de^m(t)) \le C_P \|f_\de(t)\|_{L^2(\Om_\de)}^2, \text{ for a.e.~} t \in (0,T).
	\end{equation*}
Integrating this inequality with respect to $t$ over $(0, s)$ for any $s \in (0,T]$ and using Parseval's identity $\|y_\de^m(0)\|_{L^2(\Om_\de)}^2 = \sum_{n=1}^m |(y_\de^0, \Phi_n^\de)_{L^2(\Om_\de)}|^2 \le \|y_\de^0\|_{L^2(\Om_\de)}^2$, we arrive at
\begin{equation}\label{12.10.6}
	\|y_\de^m\|_{L^\iy(0,T; L^2(\Om_\de))}^2 + \|y_\de^m\|_{L^2(0,T; V_\de )}^2 \le C\left(\|y_\de^0\|_{L^2(\Om_\de)}^2 + \|f_\de\|_{L^2(Q_\de)}^2\right),
\end{equation}
where $C=2\max\{1,C_P\}$ depends only on $\alpha$ and is independent of $m$, $\delta$, and $T$. Indeed, the pointwise-in-time energy estimate bounds each of the two nonnegative terms on the left-hand side separately by $\|y_\delta^0\|_{L^2(\Omega_\delta)}^2 + C_P\|f_\delta\|_{L^2(Q_\delta)}^2$.

Next, we estimate $\pt_t y_\de^m$ in $L^2(0,T; V_\de')$. For any $v \in V_\de $, decompose $v = v_1 + v_2$, where $v_1 = \sum_{n=1}^m (v, \Phi_n^\de)_{L^2(\Om_\de)} \Phi_n^\de \in \operatorname{span}\{\Phi_1^\de, \ldots, \Phi_m^\de\}$ and $v_2 = v - v_1$. Since $\{\Phi_n^\de\}_{n \in \N^*}$ is an orthogonal basis in $V_\de $ (as $a_\de(\Phi_k^\de, \Phi_n^\de) = \la_n^\de \delta_{kn}$), we have $\|v_1\|_{V_\de } \le \|v\|_{V_\de }$ and $(\pt_t y_\de^m(t), v_2)_{L^2(\Om_\de)} = 0$. Therefore, from \eqref{12.10.5} and Lemma \ref{11.04.L1}, we obtain for a.e.~$t \in (0,T)$,
\begin{equation*}
	\begin{split}
		\left|\lg \pt_t y_\de^m(t), v \rg_{V_\de' ,\, V_\de }\right|
		&= \left|(\pt_t y_\de^m(t), v_1)_{L^2(\Om_\de)}\right| = \left|(f_\de(t), v_1)_{L^2(\Om_\de)} - a_\de(y_\de^m(t), v_1)\right| \\
		&\le \|f_\de(t)\|_{L^2(\Om_\de)} \|v_1\|_{L^2(\Om_\de)} + \|y_\de^m(t)\|_{V_\de } \|v_1\|_{V_\de } \\
		&\le \left(\sqrt{C_P}\,\|f_\de(t)\|_{L^2(\Om_\de)} + \|y_\de^m(t)\|_{V_\de }\right) \|v\|_{V_\de }.
	\end{split}
\end{equation*}
Taking the supremum over all $v \in V_\de $ with $\|v\|_{V_\de } \le 1$, squaring, and integrating over $(0,T)$ yields
\begin{equation*}
	\|\pt_t y_\de^m\|_{L^2(0,T; V_\de')}^2 \le 2C_P \|f_\de\|_{L^2(Q_\de)}^2 + 2\|y_\de^m\|_{L^2(0,T; V_\de )}^2.
\end{equation*}
Combining this with \eqref{12.10.6}, we conclude that
\begin{equation}\label{12.10.7}
	\begin{split} 
		&\|y_\de^m\|_{L^\iy(0,T; L^2(\Om_\de))}^2 + \|y_\de^m\|_{L^2(0,T; V_\de )}^2 + \|\pt_t y_\de^m\|_{L^2(0,T; V_\de')}^2 \\
		&\le C\left(\|y_\de^0\|_{L^2(\Om_\de)}^2 + \|f_\de\|_{L^2(Q_\de)}^2\right),
	\end{split} 
\end{equation}
where $C > 0$ depends only on $\al$.

{\it Step 3}. Passage to the limit and uniqueness.

From the uniform bound \eqref{12.10.7} and the reflexivity of $L^2(0,T; V_\de )$ and $L^2(0,T; V_\de')$ (together with the Banach-Alaoglu theorem for $L^\iy(0,T; L^2(\Om_\de))$), there exist a subsequence of $\{y_\de^m\}_{m \in \N^*}$ (still denoted by $\{y_\de^m\}$) and a function
\begin{equation*}
	y_\de \in L^\iy\big(0,T; L^2(\Om_\de)\big) \cap L^2\big(0,T; V_\de \big), \text{ with }   \pt_t y_\de \in L^2\big(0,T; V_\de'\big)
\end{equation*}
such that, as $m \ra \iy$,
\begin{equation}\label{12.10.8}
	\begin{cases}
		y_\de^m \rightharpoonup y_\de & \text{weakly* in } L^\iy\big(0,T; L^2(\Om_\de)\big), \\
		y_\de^m \rightharpoonup y_\de & \text{weakly in } L^2\big(0,T; V_\de \big), \\
		\pt_t y_\de^m \rightharpoonup \pt_t y_\de & \text{weakly in } L^2\big(0,T; V_\de'\big).
	\end{cases}
\end{equation}
Moreover, by the weak lower semicontinuity of norms, passing to the $\liminf$ as $m \ra \iy$ in \eqref{12.10.7} yields the desired energy estimate stated in Theorem \ref{12.09.T1}.

{\it Step 4}. We verify that $y_\de$ satisfies conditions \textup{(i)} and \textup{(ii)} of Definition \ref{12.09.D1}. 
	
Fix any $k \in \N^*$ and any $\psi \in C^1([0,T])$. For all integers $m \ge k$, multiplying \eqref{12.10.5} (with $n = k$) by $\psi(t)$ and integrating over $(0,T)$ gives
	\begin{equation*}
		\int_0^T (\pt_t y_\de^m(t), \Phi_k^\de)_{L^2(\Om_\de)} \psi(t) \, \df t + \int_0^T a_\de(y_\de^m(t), \Phi_k^\de) \psi(t) \, \df t = \int_0^T (f_\de(t), \Phi_k^\de)_{L^2(\Om_\de)} \psi(t) \, \df t.
	\end{equation*}
	Passing to the limit as $m \ra \iy$ using \eqref{12.10.8}, we obtain
	\begin{equation}\label{12.10.9}
		\begin{split} 
		&\int_0^T \lg \pt_t y_\de(t), \Phi_k^\de \rg_{V_\de' ,\, V_\de } \psi(t) \, \df t + \int_0^T a_\de(y_\de(t), \Phi_k^\de) \psi(t) \, \df t \\
		&= \int_0^T (f_\de(t), \Phi_k^\de)_{L^2(\Om_\de)} \psi(t) \, \df t.
		\end{split} 
	\end{equation}
	Since $\psi \in C^1([0,T])$ is arbitrary and $\operatorname{span}\{\Phi_k^\de \colon k \in \N^*\}$ is dense in $V_\de $, \eqref{12.10.9} implies condition \textup{(i)} of Definition~\ref{12.09.D1}.
	
	To verify the initial condition \textup{(ii)}, choose $\psi \in C^1([0,T])$ with $\psi(0) = 1$ and $\psi(T) = 0$. Integrating by parts in time on both \eqref{12.10.5} (for $m \ge k$) and \eqref{12.10.9} yields
	\begin{equation*}
		\begin{split} 
		&-\int_0^T (y_\de^m(t), \Phi_k^\de)_{L^2(\Om_\de)} \psi'(t) \, \df t + \int_0^T a_\de(y_\de^m(t), \Phi_k^\de) \psi(t) \, \df t \\
		&= (y_\de^m(0), \Phi_k^\de)_{L^2(\Om_\de)} + \int_0^T (f_\de(t), \Phi_k^\de)_{L^2(\Om_\de)} \psi(t) \, \df t
		\end{split} 
	\end{equation*}
	and
	\begin{equation*}
		\begin{split} 
		&-\int_0^T (y_\de(t), \Phi_k^\de)_{L^2(\Om_\de)} \psi'(t) \, \df t + \int_0^T a_\de(y_\de(t), \Phi_k^\de) \psi(t) \, \df t \\
		&= (y_\de(0), \Phi_k^\de)_{L^2(\Om_\de)} + \int_0^T (f_\de(t), \Phi_k^\de)_{L^2(\Om_\de)} \psi(t) \, \df t.
		\end{split} 
	\end{equation*}
Letting $m \ra \iy$ in the first identity via \eqref{12.10.8} and noting that $(y_\de^m(0), \Phi_k^\de)_{L^2(\Om_\de)} = (y_\de^0, \Phi_k^\de)_{L^2(\Om_\de)}$ for all $m \ge k$, comparison with the second identity gives
\begin{equation*}
	(y_\de(0) - y_\de^0, \Phi_k^\de)_{L^2(\Om_\de)} = 0, \text{ for all } k \in \N^*.
\end{equation*}
Since $\{\Phi_k^\de\}_{k \in \N^*}$ is a complete orthonormal basis of $L^2(\Om_\de)$, we conclude that $y_\de(0) = y_\de^0$ in $L^2(\Om_\de)$. Thus $y_\de$ is a weak solution of \eqref{10.30.1} (or \eqref{01.08.1} when $\de = 0$).
	
	{\it Step 5}. Uniqueness.
	
Suppose $\wt y_\de$ is another weak solution corresponding to the same data $(y_\de^0, f_\de)$. Then the difference $z_\de := y_\de - \wt y_\de$ satisfies $z_\de(0) = 0$ and
\begin{equation*}
	\lg \pt_t z_\de(t), v \rg_{V_\de' ,\, V_\de } + a_\de(z_\de(t), v) = 0, \text{ for all } v \in V_\de  \text{ and a.e.~} t \in (0,T).
\end{equation*}
	Taking $v = z_\de(t)$ as a test function and using the Lions-Magenes integration-by-parts formula $\f{1}{2}\f{\df}{\df t}\|z_\de(t)\|_{L^2(\Om_\de)}^2 = \lg \pt_t z_\de(t), z_\de(t) \rg$, we obtain
	\begin{equation*}
		\f{1}{2} \f{\df}{\df t} \|z_\de(t)\|_{L^2(\Om_\de)}^2 + a_\de(z_\de(t), z_\de(t)) = 0 \quad \text{for a.e.~} t \in (0,T).
	\end{equation*}
	Integrating over $(0,t)$ and using $a_\de(z_\de, z_\de) \ge 0$ along with $z_\de(0) = 0$ gives $\|z_\de(t)\|_{L^2(\Om_\de)}^2 \le 0$ for all $t \in [0,T]$, hence $y_\de = \wt y_\de$. This completes the proof. 
\end{proof}

\begin{proof}[Proof of Proposition \ref{12.10.P1}]
	Under the parameter assumptions $\al\in [1,2)$ and $\de\in [0,\f{1}{4})$, we have the Gelfand triple
	\begin{equation*}
		V_\de \hookrightarrow L^2(\Om_\de) \hookrightarrow V_\de'
	\end{equation*}
	with continuous and dense embeddings, and $\mcD_N (\ol\Om_\de)$ is dense in $V_\de$.
	
	{\it Necessity}. 
	Suppose that $y_\de \in L^2(0,T; V_\de)$ with $\pt_t y_\de \in L^2(0,T; V_\de')$ is a weak solution of \eqref{10.30.1}. By the Lions-Magenes lemma, $y_\de \in C([0,T]; L^2(\Om_\de))$, so $y_\de(0) = y_\de^0$ holds in $L^2(\Om_\de)$. Moreover, for a.e. $t\in (0,T)$ and every $v \in V_\de$,
	\begin{equation}\label{12.10.10}
		\langle \pt_t y_\de(t), v \rangle_{V_\de', V_\de}
		+ \int_{\Om_\de} w_\de \nabla y_\de(t)\cdot \nabla v \df x
		= \int_{\Om_\de} f_\de(t) v \df x.
	\end{equation}
	Let $\psi \in C^\iy([0,T]; \mcD_N (\ol\Om_\de))$ satisfy $\psi(T)=0$. Testing \eqref{12.10.10} with $v = \psi(t)$ and integrating over $(0,T)$ gives
	\begin{equation*}
		\int_0^T \langle \pt_t y_\de(t), \psi(t) \rangle_{V_\de', V_\de} \df t
		+ \iint_{Q_\de} w_\de \nabla y_\de \cdot \nabla \psi \df x\df t
		= \iint_{Q_\de} f_\de \psi \df x\df t.
	\end{equation*}
	Since $y_\de, \psi \in H^1(0,T; V_\de') \cap L^2(0,T; V_\de)$ and $\psi(T)=0$, integration by parts in time yields
	\begin{equation*}
		\begin{split} 
			\int_0^T \langle \pt_t y_\de(t), \psi(t) \rangle_{V_\de', V_\de} \df t
			&= \big(y_\de(T), \psi(T)\big)_{L^2(\Om_\de)}
			- \big(y_\de(0), \psi(0)\big)_{L^2(\Om_\de)}
			- \iint_{Q_\de} y_\de \pt_t \psi \df x\df t
			\\
			&= -\int_{\Om_\de} y_\de^0 \psi(0) \df x
			- \iint_{Q_\de} y_\de \pt_t \psi \df x\df t.
		\end{split} 
	\end{equation*}
	Substituting this identity into the previous equality yields \eqref{12.10.4}.
	
	\emph{Sufficiency}. 
	Suppose that $y_\de \in L^2(0,T; V_\de)$ satisfies \eqref{12.10.4} for all $\psi \in C^\iy([0,T]; \mcD_N (\ol\Om_\de))$ with $\psi(T)=0$. For a.e. $t\in (0,T)$, define $g_\de(t) \in V_\de'$ by
	\begin{equation*}
		\langle g_\de(t), v \rangle_{V_\de', V_\de}
		:= -\int_{\Om_\de} w_\de \nabla y_\de(t)\cdot \nabla v \df x
		+ \int_{\Om_\de} f_\de(t) v \df x,
		\mbox{ for all } v \in V_\de.
	\end{equation*}
	By the Cauchy-Schwarz inequality and the continuous embedding $V_\de \hookrightarrow L^2(\Om_\de)$ (with embedding constant $C_\de > 0$),
	\begin{equation*}
		\big|\langle g_\de(t), v \rangle_{V_\de', V_\de}\big|
		\le \Big(\|w_\de^\f{1}{2}\nabla y_\de(t)\|_{L^2(\Om_\de)} + C_\de \|f_\de(t)\|_{L^2(\Om_\de)}\Big)\|v\|_{V_\de}.
	\end{equation*}
	Since $y_\de \in L^2(0,T; V_\de)$ and $f_\de \in L^2(Q_\de)$, it follows that $g_\de \in L^2(0,T; V_\de')$.
	
	Now take $\psi(x,t) = \eta(t)\phi(x)$ with $\eta \in C_c^\iy(0,T)$ and $\phi \in \mcD_N (\ol\Om_\de)$. Since $\eta(0)=\eta(T)=0$, \eqref{12.10.4} reduces to
	\begin{equation*}
		-\int_0^T (y_\de(t), \phi)_{L^2(\Om_\de)} \eta'(t) \df t
		= \int_0^T \langle g_\de(t), \phi \rangle_{V_\de', V_\de} \eta(t) \df t.
	\end{equation*}
	By the density of $\mcD_N (\ol\Om_\de)$ in $V_\de$, the same identity holds for all $\phi \in V_\de$. Hence $\pt_t y_\de = g_\de$ in $\mcD'(0,T; V_\de')$, which implies $\pt_t y_\de \in L^2(0,T; V_\de')$ and \eqref{12.10.10} for a.e. $t\in (0,T)$ and all $v \in V_\de$.
	
	It remains to recover the initial condition. Because $y_\de \in L^2(0,T; V_\de)$ and $\pt_t y_\de \in L^2(0,T; V_\de')$, we have $y_\de \in C([0,T]; L^2(\Om_\de))$. Choose $\eta \in C^\iy([0,T])$ with $\eta(0)=1$ and $\eta(T)=0$, and set $\psi(x,t) = \eta(t)\phi(x)$ for an arbitrary $\phi \in \mcD_N (\ol\Om_\de)$. Integrating \eqref{12.10.10} against $\psi$ and integrating by parts in time (as in the necessity part) gives
	\begin{equation*}
		-\iint_{Q_\de} y_\de \pt_t\psi \df x\df t
		+ \iint_{Q_\de} w_\de \nabla y_\de \cdot \nabla\psi \df x\df t
		= \iint_{Q_\de} f_\de \psi \df x\df t
		+ \int_{\Om_\de} y_\de(0)\phi \df x.
	\end{equation*}
	Comparing this with \eqref{12.10.4} yields
	\begin{equation*}
		\int_{\Om_\de} \big(y_\de(0) - y_\de^0\big)\phi \df x = 0, \mbox{ for all }\phi \in \mcD_N (\ol\Om_\de).
	\end{equation*}
	By the density of $\mcD_N (\ol\Om_\de)$ in $V_\de$ and of $V_\de$ in $L^2(\Om_\de)$, we conclude that $y_\de(0) = y_\de^0$ in $L^2(\Om_\de)$. Therefore, $y_\de$ is a weak solution of \eqref{10.30.1}.
\end{proof}

\begin{proof}[Proof of Theorem~\ref{12.10.T1}]
	For each $m \in \N^*$, let $y_\de^m(x,t) = \sum_{n=1}^m y_{\de,n}^m(t)\Phi_n^\de(x)$ be the Galerkin approximation defined by \eqref{12.10.1}-\eqref{12.10.3}, where $\{\Phi_n^\de\}_{n \in \N^*} \s D(\mcA_\de)$ is the $L^2(\Om_\de)$-orthonormal eigenbasis of $\mcA_\de$ with eigenvalues $\{\la_n^\de\}_{n \in \N^*}$ satisfying $\mcA_\de \Phi_n^\de = \la_n^\de \Phi_n^\de$ and $a_\de(\Phi_k^\de, \Phi_n^\de) = \la_n^\de \delta_{kn}$. Recall that $y_\de^m$ satisfies \eqref{12.10.5}:
	\begin{equation*}
		(\pt_t y_\de^m(t), \Phi_n^\de)_{L^2(\Om_\de)} + a_\de(y_\de^m(t), \Phi_n^\de) = (f_\de(t), \Phi_n^\de)_{L^2(\Om_\de)}, \quad n = 1, \ldots, m.
	\end{equation*}
	
	\emph{Step 1}. Uniform estimates. 
	
	From \eqref{12.10.6} in the proof of Theorem~\ref{12.09.T1}, we already have
	\begin{equation}\label{12.10.12}
		\|y_\de^m\|_{L^\iy(0,T; L^2(\Om_\de))}^2
		\le \|y_\de^0\|_{L^2(\Om_\de)}^2 + C_P \|f_\de\|_{L^2(Q_\de)}^2,
	\end{equation}
	where $C_P = C(\al) > 0$ is the constant from Lemma~\ref{11.04.L1} (independent of $m$, $\de$, and $T$).
	
	Next, multiplying \eqref{12.10.5} by $(y_{\de,n}^m)'(t)$ and summing over $n = 1, \ldots, m$ yields, for a.e.~$t \in (0,T)$,
	\begin{equation*}
		\begin{split} 
		\|\pt_t y_\de^m(t)\|_{L^2(\Om_\de)}^2 + \f{1}{2}\f{\df}{\df t} a_\de(y_\de^m(t), y_\de^m(t))
		&= (f_\de(t), \pt_t y_\de^m(t))_{L^2(\Om_\de)}
		\\
		&\le \f{1}{2}\|\pt_t y_\de^m(t)\|_{L^2(\Om_\de)}^2 + \f{1}{2}\|f_\de(t)\|_{L^2(\Om_\de)}^2.
		\end{split} 
	\end{equation*}
	Absorbing $\f{1}{2}\|\pt_t y_\de^m(t)\|_{L^2(\Om_\de)}^2$, multiplying by $2$, and integrating over $(0,s)$ for any $s \in (0,T]$, we obtain
	\begin{equation*}
		a_\de(y_\de^m(s), y_\de^m(s)) + \int_0^s \|\pt_t y_\de^m(t)\|_{L^2(\Om_\de)}^2 \, \df t
		\le a_\de(y_\de^m(0), y_\de^m(0)) + \|f_\de\|_{L^2(Q_\de)}^2.
	\end{equation*}
	Since $y_\de^0 \in V_\de$, the expansion $y_\de^0 = \sum_{n=1}^\iy (y_\de^0, \Phi_n^\de)_{L^2(\Om_\de)} \Phi_n^\de$ converges in $V_\de$, and orthogonality gives
	\begin{equation*}
		a_\de(y_\de^m(0), y_\de^m(0))
		= \sum_{n=1}^m \la_n^\de \left|(y_\de^0, \Phi_n^\de)_{L^2(\Om_\de)}\right|^2
		\le \sum_{n=1}^\iy \la_n^\de \left|(y_\de^0, \Phi_n^\de)_{L^2(\Om_\de)}\right|^2
		= a_\de(y_\de^0, y_\de^0).
	\end{equation*}
	Taking the supremum over $s \in (0,T]$ and setting $s = T$, then adding the two bounds, we arrive at
	\begin{equation}\label{12.10.13}
		\|a_\de(y_\de^m(\cdot), y_\de^m(\cdot))\|_{L^\iy(0,T)} + \|\pt_t y_\de^m\|_{L^2(Q_\de)}^2
		\le 2\left(a_\de(y_\de^0, y_\de^0) + \|f_\de\|_{L^2(Q_\de)}^2\right).
	\end{equation}
	
	To estimate $\mcA_\de y_\de^m$, multiply \eqref{12.10.5} by $\la_n^\de y_{\de,n}^m(t)$ and sum over $n = 1, \ldots, m$. Using $(\Phi_k^\de, \mcA_\de \Phi_n^\de)_{L^2(\Om_\de)} = \la_n^\de \delta_{kn} = a_\de(\Phi_k^\de, \Phi_n^\de)$, we obtain
	\begin{equation*}
		\begin{split} 
		\f{1}{2}\f{\df}{\df t} a_\de(y_\de^m(t), y_\de^m(t)) + \|\mcA_\de y_\de^m(t)\|_{L^2(\Om_\de)}^2
		&= (f_\de(t), \mcA_\de y_\de^m(t))_{L^2(\Om_\de)}
		\\
		&\le \f{1}{2}\|\mcA_\de y_\de^m(t)\|_{L^2(\Om_\de)}^2 + \f{1}{2}\|f_\de(t)\|_{L^2(\Om_\de)}^2.
		\end{split} 
	\end{equation*}
	Absorbing $\f{1}{2}\|\mcA_\de y_\de^m(t)\|_{L^2(\Om_\de)}^2$, multiplying by $2$, and integrating over $(0,T)$ gives
	\begin{equation}\label{12.10.14}
		\|\mcA_\de y_\de^m\|_{L^2(Q_\de)}^2
		\le a_\de(y_\de^m(0), y_\de^m(0)) + \|f_\de\|_{L^2(Q_\de)}^2
		\le a_\de(y_\de^0, y_\de^0) + \|f_\de\|_{L^2(Q_\de)}^2.
	\end{equation}
	For every $u \in D(\mcA_\de)$, testing $a_\de(u,v) = (\mcA_\de u, v)_{L^2(\Om_\de)}$ with $v \in C_c^\iy(\Om_\de) \s V_\de$ yields $\mcA_\de u = -\Div(w_\de \nabla u)$ in $\mcD'(\Om_\de)$. Since $y_\de^m(t) \in \operatorname{span}\{\Phi_1^\de, \ldots, \Phi_m^\de\} \s D(\mcA_\de)$, we have $\|\Div(w_\de \nabla y_\de^m)\|_{L^2(Q_\de)} = \|\mcA_\de y_\de^m\|_{L^2(Q_\de)}$. Combining \eqref{12.10.12}-\eqref{12.10.14} yields
	\begin{equation}\label{12.10.15}
		\begin{split}
			&\|y_\de^m\|_{L^\iy(0,T; H^1(\Om_\de; w_\de))}
			+ \|\pt_t y_\de^m\|_{L^2(Q_\de)}
			+ \|\Div(w_\de \nabla y_\de^m)\|_{L^2(Q_\de)} \\
			&\le C\left(\|y_\de^0\|_{H^1(\Om_\de; w_\de)} + \|f_\de\|_{L^2(Q_\de)}\right),
		\end{split}
	\end{equation}
	where $C > 0$ depends only on $\al$ (and is independent of $m$, $\de$, and $T$).
	
	\emph{Step 2}. Passage to the limit.
	
	By \eqref{12.10.15}, reflexivity, and the Banach-Alaoglu theorem, passing to a subsequence (still denoted by $\{y_\de^m\}$) gives a limit $\wt y _\de$ such that, as $m \ra \iy$,
	\begin{equation*}
		\begin{cases}
			y_\de^m \ra \wt y _\de & \text{weakly-* in } L^\iy(0,T; V_\de), \\
			\pt_t y_\de^m \ra \pt_t \wt y _\de & \text{weakly in } L^2(Q_\de), \\
			\Div(w_\de \nabla y_\de^m) \ra \Div(w_\de \nabla \wt y _\de) & \text{weakly in } L^2(Q_\de),
		\end{cases}
	\end{equation*}
	where the last identification follows from testing against $C_c^\iy(Q_\de)$. By the same argument as in Step~4 of the proof of Theorem~\ref{12.09.T1}, $\wt y _\de$ is a weak solution of \eqref{10.30.1} with data $(y_\de^0, f_\de)$; by uniqueness (Theorem~\ref{12.09.T1}), $\wt y _\de = y_\de$.
	
	Consequently, $y_\de \in H^1(0,T; L^2(\Om_\de)) \cap L^\iy(0,T; V_\de)$ with $-\Div(w_\de \nabla y_\de) \in L^2(Q_\de)$, so $y_\de \in L^2(0,T; V_\de \cap H^2(\Om_\de; w_\de))$. Finally, passing to the $\liminf$ as $m \ra \iy$ in \eqref{12.10.15} by weak and weak-* lower semicontinuity establishes \eqref{12.10.11}.
\end{proof}

\section*{Conflict of interest}
The authors declare that they have no conflict of interest.

\section*{Data availability}
No external datasets were used in this article. All results are established
analytically.

\end{document}